\documentclass[10pt,a4paper]{amsart}
\usepackage[T1]{fontenc}
\IfFileExists{sfrm1000.pfb}{}{\IfFileExists{lmodern.sty}{\usepackage[nomath]{lmodern}}{}}
\usepackage{amsmath,amsfonts,amssymb,amsthm}
\usepackage{enumerate}
\usepackage{color}
\usepackage{cite}
\usepackage{latexsym}
\usepackage{mathrsfs}
\IfFileExists{dutchcal.sty}{\usepackage{dutchcal}}{}
\IfFileExists{dsfont.sty}{\usepackage{dsfont}}{}
\providecommand{\mathds}[1]{\mathbf{#1}}
\usepackage{hyperref}

\allowdisplaybreaks
\makeatletter
\DeclareRobustCommand*{\bfseries}{%
  \not@math@alphabet\bfseries\mathbf
  \fontseries\bfdefault\selectfont
  \boldmath
}
\makeatother

\newtheorem{theorem}{Theorem}
\newtheorem{lemma}{Lemma}[section]
\newtheorem{proposition}[lemma]{Proposition}

\theoremstyle{definition}
\newtheorem{remark}[lemma]{Remark}
\numberwithin{equation}{section}

\def\eqn#1#2$$#3$${\begin{equation}\label{#1}#3\end{equation}}
\newcommand{\rif}[1]{\eqref{#1}}
\newcommand{\trif}[1]{\textnormal{(\ref{#1})}}
\newcommand{\stackleq}[1]{\stackrel{\rif{#1}}{\leq}}
\newcommand{\er}{\mathbb{R}}
\newcommand{\en}{\mathbb{N}}
\newcommand{\snr}[1]{\lvert #1\rvert}

\newcommand{\nr}[1]{\lVert #1\rVert}
\newcommand{\mint}{\mathop{\int\hskip -1,05em -\, \!\!\!}\nolimits}
\newcommand{\dx}{\,{\rm d}x}
\newcommand{\dy}{\,{\rm d}y}
\newcommand{\dla}{\,{\rm d}\lambda}

\newcommand{\data}{\textnormal{\texttt{data}}}
\newcommand{\datah}{\data_{\textnormal{\texttt{h}}}}
\newcommand{\di}{\operatorname{div}}
\newcommand{\tr}{\operatorname{trace}}
\newcommand{\loc}{\operatorname{loc}}
\newcommand{\supp}{\operatorname{supp}}

\newcommand{\sym}{\operatorname{sym}}
\newcommand{\B}{\mathcal{B}}
\newcommand{\rB}{\textnormal{B}}
\newcommand{\eps}{\varepsilon}
\newcommand{\ind}{\mathds{1}}
\newcommand{\bA}{\mathbb{A}}
\newcommand{\bB}{\mathbb{B}}
\newcommand{\bS}{\mathbb{S}}
\newcommand{\bM}{\mathbb{M}}
\newcommand{\bI}{\mathbb{I}}
\newcommand{\bV}{\mathbb{V}}
\newcommand{\bE}{\mathbb{E}}

\author[De Filippis]{Cristiana De Filippis}  \address{Cristiana De Filippis\\Section of Mathematics, University of Geneva\\Rue du Conseil-G\'en\'eral 7-9, 1205 Geneva,
Switzerland} \email{\url{cristianadefilippis92@gmail.com}}
\author[Kuusi]{Tuomo Kuusi}  \address{Tuomo Kuusi\\Department of Mathematics and Statistics, University of Helsinki\\ Gustaf Hällströmin katu 2, FI-00014 Helsinki, Finland} \email{\url{tuomo.kuusi@helsinki.fi}}
\author[Mingione]{Giuseppe Mingione}  \address{Giuseppe Mingione\\Dipartimento SMFI, Universit\`a di Parma\\ Parco Area delle Scienze 53/A, 43124 Parma, Italy} \email{\url{giuseppe.mingione@unipr.it}}

\hypersetup{pdftitle={Degenerate Nonlinear Calderón-Zygmund theory}}
\hypersetup{pdfauthor={Cristiana De Filippis, Tuomo Kuusi, Giuseppe Mingione}}


\keywords{Regularity, Nonlinear degenerate equations, Calderón-Zygmund theory\vspace{1mm}}

\title[Degenerate Nonlinear Calderón-Zygmund theory]{Degenerate Nonlinear Calderón-Zygmund theory}

\begin{document}

\begin{abstract} If $2<p< \infty$ and $2\leq \gamma < \infty$, then 
$
\di \, (|Du|^{p-2}Du) \in L^\gamma_{\loc} \Rightarrow D(|Du|^{p-2}Du)\in L^{\gamma}_{\loc}.
$
 \end{abstract}

\maketitle

\setcounter{tocdepth}{1}
{\small \tableofcontents}

\section{Introduction}\label{sec.intro}
In this paper we conclude our study, initiated in \cite{DKM}, aimed at extending the classical Calder\'on-Zygmund theory to the case of quasilinear, possibly degenerate equations. While for a comprehensive description of the problem we refer to the introduction of \cite{DKM}, here we briefly recall the setting in the model case we are mainly interested in, that is, the one of the $p$-Laplacean equation 
\eqn{plap}
$$
-\di (\snr{Du}^{p-2}Du)=\mu \qquad \mbox{in $\Omega$}.
$$
Here, as in the rest of the paper, $\Omega \subset \er^n$ denotes a bounded domain and $n\geq 2$. 
In \cite{DKM} we have proved that 
\eqn{linearcz}
$$
\mu \in L^{\gamma}_{\loc}(\Omega) \Longrightarrow D(\snr{Du}^{p-2}Du) \in L^{\gamma}_{\loc}(\Omega;\er^{n\times n})
$$
holds whenever 
$$
1<p <\infty, \qquad 1<\gamma < 2+\sigma_0
$$
for some positive constant $\sigma_0$ depending only on $n$ and $p$.  
Moreover, we have also considered the case where $\mu$ is a general Radon measure. We have in other words  considered the case where the right-hand side $\mu$ does not necessarily belong to the dual space $W^{-1,p'}$; we refer to \cite{min7,min10} for a larger discussion on such a case. Note that when $p=2$ the result in \rif{linearcz} is a classical achievement of Calder\'on and Zygmund \cite{cz52}. Indeed, for the Poisson equation $-\Delta u =\mu$, the classical Calder\'on-Zygmund theory asserts that
$$
\mu \in L^{\gamma}_{\loc}(\Omega) \Longrightarrow D^2u \in L^{\gamma}_{\loc}(\Omega;\er^{n\times n})\qquad \mbox{for every} \ \gamma \in (1,\infty)\,.
$$
When passing to degenerate equations as in \rif{plap}, the Hessian of $u$ is no longer the right object to look at\footnote{In general, second derivatives of solutions fail to be integrable in the case $p>2$.}, and it is by now clear that its role is played by the gradient of the flux $a(Du)=\snr{Du}^{p-2}Du$, often called the stress field, as initially pointed out in \cite{AKM}. After all, equation \rif{plap} is nothing but a prescription on the trace of the matrix $Da(Du)$, that is
$
-\tr Da(Du) =\mu,
$
and  \rif{linearcz} amounts to controlling all the entries of such a matrix in terms of its trace. An interesting fact is that for $1<p<2$, the implication \rif{linearcz} cannot in
general be extended to every finite exponent $\gamma>1$. In this paper we devote ourselves to the study of the remaining case
$$
2<p <\infty, \qquad 2\leq \gamma <\infty
$$
proving that \rif{linearcz} holds in this range for energy solutions\footnote{Let $\mu \in L^{1}_{\loc}(\Omega)$ and let $a\colon \er^n \to \er^n$ be a continuous vector field such that $\snr{a(z)}\lesssim |z|^{p-1}+1$. We recall that a function $u \in W^{1,p}_{\loc}(\Omega)$ is a weak or energy solution to $-\di a(Du)=\mu$ in $\Omega$ if
\eqn{weakform}
$$
\int_{\Omega}\langle a(Du), D\varphi \rangle \dx = \int_{\Omega} \mu \varphi \dx
$$
holds for every $\varphi \in C^{\infty}_{0}(\Omega)$.
In this case we have $a(Du)\in L^{p'}_{\loc}(\Omega;\er^n)$, and therefore, for every ball $\rB\Subset \Omega$, the left-hand side in \rif{weakform} defines a linear and continuous functional on $W^{1,p}_0(\rB)$. As a consequence, when $\mu \in L^2(\rB)$, a standard density argument shows that \rif{weakform} continues to hold whenever $\varphi \in W^{1,p}_0(\rB)$; here we use that $p>2$ and therefore $W^{1,p}_0(\rB)\subset L^{2}(\rB)$. We shall use this fact without further mention. 
}. Results as in \rif{linearcz} are tightly linked to the maximal regularity of solutions to the homogeneous equation 
\eqn{plaph}
$$
-\di (\snr{Dh}^{p-2}Dh)=0\,.
$$
To see this in the simplest possible way, let us assume that \rif{linearcz} holds for every $1< \gamma<\infty$. Taking $\mu \equiv 0$, Morrey's embedding theorem then implies that the flux $\snr{Dh}^{p-2}Dh$ of any $p$-harmonic function $h$ is locally H\"older continuous with every exponent $\beta <1$. On the other hand, the inverse of the map $z \mapsto \snr{z}^{p-2}z$ is H\"older continuous with exponent $1/(p-1)$, and no better than this. The conclusion is that
\eqn{almostcp}
$$
Dh \in C^{0,\beta}_{\loc}(\Omega;\er^n) \qquad \mbox{for every} \ \beta < \frac{1}{p-1}\,.
$$
Establishing \rif{almostcp} up to the endpoint $\beta=1/(p-1)$
was a long-standing open problem for $n\geq 3$, until it was
recently settled, with the aid of AI, in a stream of papers.
See \cite{BDFDKMN} and the references therein.
In the plane this was known to hold as a consequence of the
fact that the complex gradient of a planar $p$-harmonic function
is a quasiregular mapping \cite{BK, BI, IM}.
The full $C^{p'}$-regularity conjecture, that is, the one
concerning solutions to \rif{plap} with bounded right-hand
side, was established in the plane in \cite{ATU1}.
In higher dimensions, it was shown in \cite{ATU2} that
the conjecture follows from the availability of
$C^{1,\alpha}$-estimates for $p$-harmonic functions
with $\alpha>1/(p-1)$. The full conjecture has now been
established in arbitrary dimension in \cite{BDFDKMN}
and \cite{LO}. 
For the regularity of solutions to \rif{plaph} we refer
to the classical papers of DiBenedetto \cite{DB} and
Manfredi \cite{man86,man88}.

In this paper, as often happens in regularity theory,
we reverse the arrow and use the endpoint version of
\rif{almostcp} to prove \rif{linearcz} for $p>2$
and $2<\gamma<\infty$. In doing this, we shall actually prove a slightly more general, this time conditional result for general equations of the type 
\eqn{pde}
$$
-\di a(Du)=\mu \qquad \mbox{in} \ \Omega
$$
modelled on \rif{plap} in the sense specified in Section \ref{sec.ass} below. In this case we have a conditional result, in the sense that we shall assume that the quantitative endpoint estimate \rif{assh} holds for solutions to the homogeneous equation
\eqn{hom}
$$
-\di a(Dh)=0 \qquad \mbox{in} \ \Omega\,.
$$
In this case we shall prove that 
\eqn{nonlinearcz}
$$
\mu \in L^{\gamma}_{\loc}(\Omega) \Longrightarrow a(Du) \in W^{1,\gamma}_{\loc}(\Omega;\er^n)\,.
$$
In other words, we show that the validity of the
$C^{1,1/(p-1)}$-estimate for solutions to the homogeneous
equation \rif{hom} implies \rif{nonlinearcz} for every
$\gamma>2$. Combining this with the results in \cite{DKM}
gives the full range $1<\gamma<\infty$.

We remark that, over the last decades, considerable effort
has been devoted to developing a Calder\'on-Zygmund theory
for the gradients of solutions to linear and nonlinear
equations and systems. See for instance
\cite{AM, BK22,BOR,BW,CP,dm93,DK,Iw,Kry}.
In \cite{DKM} and in the present paper we develop
a corresponding nonlinear Calder\'on-Zygmund theory
at the level of the derivatives of the flux.

\subsection{Assumptions and results}\label{sec.ass} Here we detail the results and the assumptions. We consider a vector field $a\in C^{1}(\er^n;\er^n)$ such that
\eqn{assa}
$$
\begin{cases}
\ \snr{\partial a(z)} \leq \Lambda(\snr{z}^2+s^2)^{\frac{p-2}{2}}\\[4pt]
\ \displaystyle\frac{1}{\Lambda}(\snr{z}^2+s^2)^{\frac{p-2}{2}}\snr{\xi}^2\leq \langle \partial a(z)\xi, \xi\rangle
\end{cases}
$$
hold whenever $z, \xi \in \er^n$, where $\Lambda \geq 1$ and $s\geq 0$ are fixed constants and, as already mentioned, $p>2$. As subtracting a constant vector from $a(\cdot)$ changes neither equation \rif{pde} nor the matrix $Da(Du)$, we shall permanently adopt the normalization
\eqn{azero}
$$
a(0)=0\,.
$$
As for the continuity of $\partial a(\cdot)$, we shall consider the condition
\eqn{assom}
$$
\snr{\partial a(z_1)-\partial a(z_2)} \leq (\snr{z_1}^2+\snr{z_2}^2+s^2)^{\frac{p-2}{2}}\, \omega\left(\frac{\snr{z_1-z_2}}{s+\snr{z_1}+\snr{z_2}}\right)\,,
$$
to hold for all $z_1, z_2 \in \er^n$ such that $s+\snr{z_1}+\snr{z_2}>0$, where $\omega\colon [0,\infty)\to [0,\infty)$ is a modulus of continuity, i.e., a non-decreasing, continuous  function such that $\omega(t)\to 0=\omega(0)$ as $t\to 0$. Assumption \rif{assom} is of purely qualitative nature. In particular, no Dini type condition is imposed on
$\omega(\cdot)$, in contrast to what happens when
considering, for instance, singular integrals. \footnote{Note that \rif{assom} is automatically satisfied by vector fields that are positively $(p-1)$-homogeneous, as the one in \rif{plap}, as well as by the nondegenerate model $z \mapsto (\snr{z}^2+s^2)^{(p-2)/2}z$; see Remark \ref{r.3} below.}

Finally, the conditional part of our result involves the following a priori estimate for solutions to the homogeneous equation: the inequality
\eqn{assh}
$$
\nr{Dh}_{L^{\infty}(B_{3R/4})} + R^{\frac{1}{p-1}}\, [Dh]_{0,\frac 1{p-1};B_{3R/4}} \leq c_{H} \left(\mint_{B_{R}}\snr{Dh}^p\dx\right)^{1/p} + c_Hs  
$$
holds whenever $B_{R}\subset \er^n$ is a ball and $h \in W^{1,p}(B_{R})$ is a weak solution to $-\di a(Dh)=0$ in $B_{R}$, where $c_{H}\geq 1$ is a fixed constant. This is nothing but the quantitative, zero-datum version of the $C^{p'}$-regularity conjecture, formulated for the vector field $a(\cdot)$. The notation concerning H\"older seminorms is fixed in \rif{holdersemi} below; see Section \ref{sec.not} for the notation adopted in this paper. 
\begin{theorem}\label{t.1}
Let $u\in W^{1,p}_{\loc}(\Omega)$ be a weak solution to \trif{pde}, under assumptions \trif{assa}-\trif{assh} with $p>2$, and let $\mu \in L^{\gamma}_{\loc}(\Omega)$ for some $\gamma \in (2,\infty)$. Then $a(Du)\in W^{1,\gamma}_{\loc}(\Omega;\er^n)$ and the estimate
\eqn{mainest}
$$
\left(\mint_{B_{R}}\snr{Da(Du)}^{\gamma}\dx\right)^{1/\gamma} \leq \frac{c}{R}\mint_{B_{2R}}\snr{a(Du)-a_0}\dx + c\left(\mint_{B_{2R}}\snr{\mu}^{\gamma}\dx\right)^{1/\gamma}
$$
holds whenever $B_{2R}\Subset \Omega$ is a ball and $a_0 \in \er^n$, where $c\equiv c(n,p,\Lambda,\omega(\cdot), c_{H},\gamma)$.
\end{theorem}
In the model case \rif{plap}, assumptions
\rif{assa}-\rif{assom} are satisfied with $s=0$,
while \rif{assh} follows from
\cite[Theorem~2, (1.6)]{BDFDKMN}, where in fact
a H\"older exponent strictly larger than $1/(p-1)$
is obtained. Theorem \ref{t.1} therefore yields
the following corollary, which is in fact the main
result of the paper.
\begin{theorem}\label{c.1}
Let $u\in W^{1,p}_{\loc}(\Omega)$ be a weak solution to \rif{plap} with $\mu\in L^{\gamma}_{\loc}(\Omega)$ for some $\gamma\in (2,\infty)$. Then
$$
\left(\mint_{B_{R}}\snr{D(\snr{Du}^{p-2}Du)}^{\gamma}\dx\right)^{1/\gamma}
\leq \frac{c}{R} \mint_{B_{2R}}\snr{Du}^{p-1}\dx
+ c\left(\mint_{B_{2R}}\snr{\mu}^{\gamma}\dx\right)^{1/\gamma}
$$
holds whenever $B_{2R}\Subset \Omega$ is a ball, where $c\equiv c(n,p,\gamma)$.
\end{theorem}
An endpoint analogue of this result is given in
Theorem \ref{t.bmo} in Section \ref{sec.lim}.

\subsection{Techniques and a second-order
\texorpdfstring{$p$}{p}-harmonic approximation}\label{sec.tech}

For simplicity, let us focus here on the model case \rif{plap}.
The techniques used in this paper initially rely on a number of arguments
scattered in \cite{AM,AKM,CM,dm04,DKM,km13,km18}, combined with
some novel linearization arguments allowing us to fully exploit
the endpoint version of \rif{almostcp}, that is, the one
corresponding to $\beta=1/(p-1)$. For this, see
Section \ref{sec.heur} below. A crucial new ingredient is a
second-order $p$-harmonic approximation lemma extending the
harmonic type approximation lemmas used in the regularity
theory of elliptic systems and in the Calculus of Variations.
We refer to \cite{dm09} for a survey. We believe that the
following result is of independent interest.

\begin{theorem}[Second-order $p$-harmonic approximation]\label{t.2}
Let $p>2$, $q\in(2,\infty)$.
There exists a constant $c_q\equiv c_q(n,p,q)\geq 1$ such that,
for every $\eps\in(0,1)$, there exist numbers
$$
K_{\eps}\equiv K_{\eps}(n,p,q,\eps)\geq 1
\qquad\mbox{and}\qquad
\delta\equiv\delta(n,p,q,\eps)\in(0,1)
$$
with the following property. Let $u\in W^{1,p}(B_{\varrho})$
be a weak solution to 
$$-\di (|Du|^{p-2}Du)=\mu$$ 
in $B_{\varrho}$, with
$\mu\in L^2(B_{\varrho})$, and assume that
\eqn{soa1}
$$
\left(\mint_{B_{\varrho}}\snr{|Du|^{p-2}Du-a_0}^2\dx\right)^{1/2}
\leq \varrho\lambda
\qquad\mbox{and}\qquad
\left(\mint_{B_{\varrho}}\snr{\mu}^2\dx\right)^{1/2}
\leq\delta\lambda
$$
hold for some $a_0\in\er^n$ and $\lambda>0$.
Then there exists a map
$\bV\in L^q(B_{\varrho/2};\er^{n\times n})$ such that
\eqn{soa2}
$$
\left(\mint_{B_{\varrho/2}}\snr{\bV}^q\dx\right)^{1/q}
\leq c_q\lambda
\qquad\mbox{and}\qquad
\left(\mint_{B_{\varrho/2}}\snr{D(|Du|^{p-2}Du)-\bV}^2\dx\right)^{1/2}
\leq\eps\lambda\,.
$$
More precisely, $\bV$ can be chosen as follows.
\begin{enumerate}[(i)]
\item If $\snr{a_0}\leq K_{\eps}\varrho\lambda$, then there exists
a $p$-harmonic function $h\in W^{1,p}(B_{\varrho})$ such that
$$
\bV=D(\snr{Dh}^{p-2}Dh)
\qquad\mbox{a.e. in } B_{\varrho/2}\,.
$$
\item If $\snr{a_0}>K_{\eps}\varrho\lambda$, let
$$
e:=\frac{a_0}{\snr{a_0}}\qquad\mbox{and}\qquad
\bA:=\bI+(p-2)e\otimes e\,.
$$
Then there exists a weak solution
$w\in W^{1,2}(B_{\varrho})$ to $-\di(\bA Dw)=0$ in
$B_{\varrho}$ such that
$$
\bV=\bA D^2w\qquad\mbox{in } B_{\varrho/2}\,.
$$
\end{enumerate}
\end{theorem}
Notice that, under the assumptions of Theorem \ref{t.2},
Proposition \ref{p.1} below guarantees that
$\snr{Du}^{p-2}Du\in W^{1,2}_{\loc}(B_{\varrho};\er^n)$,
so that \rif{soa2} makes sense.
The statement of Theorem \ref{t.2} reflects a classical regularity
alternative between $p$-harmonic and $\mathcal A$-harmonic
approximation, which was introduced in \cite{dm04} in the context
of degenerate quasiconvex integrals and later used in \cite{km18}
in the setting of nonlinear potential theory. Here such an
alternative occurs at the level of the derivatives of
$\snr{Du}^{p-2}Du$. The choice between the two types of
approximations depends on the size of the constant vector $a_0$
around which the flux oscillates, and therefore on the size of the flux itself. Such alternatives were originally pioneered in  the fundamental work of Uraltseva \cite{Ur} and Uhlenbeck \cite{Uh}. 
Theorem \ref{t.2} is obtained as a special case of the more
general compactness argument developed in Section \ref{sec.comp}.

In proving Theorem \ref{t.2}, we exploit the higher integrability
properties of $D(\snr{Dh}^{p-2}Dh)$, where $h$ is an energy
solution to \rif{plaph}. These are established in Section
\ref{sec.hom} and this is precisely where the quantitative
regularity estimate \rif{assh} comes into play. It is a sort
of reverse inequality. Indeed, since $h$ is a solution, one
can essentially reverse the embedding argument leading to
\rif{almostcp} and reconstruct the integrability of the
derivatives of the flux from the regularity of the gradient.

Theorem \ref{t.2} thus provides the two basic ingredients
of our approach, namely the higher integrability of the
comparison field $\bV$, which coincides with
$D(\snr{Dh}^{p-2}Dh)$ in the degenerate regime, and its
closeness to $D(\snr{Du}^{p-2}Du)$ in $L^2$. These two
ingredients, in the more general form provided by Lemma
\ref{p.3}, are then combined by adapting a nonlinear exit
time argument originally developed in \cite{AM}, thereby
completing the proof of Theorem \ref{t.1} in Section
\ref{sec.proof}.

\subsection{The role of the exponent \texorpdfstring{$1/(p-1)$}{1/(p-1)} and compensation of degeneracy}\label{sec.heur}

Calder\'on-Zygmund theory is essentially a perturbation theory, in the sense that even for the Poisson equation $-\Delta u=\mu$ regularity properties can be inferred, in terms of those of the datum $\mu$, from those of solutions to the homogeneous equation
\eqn{lineare}
$$
-\Delta h=0\,.
$$
This can be done in a number of ways, either via classical representation formulae or via more modern comparison methods, at a direct PDE level \cite[Chapter 10]{Gi}. In our case the role of \rif{lineare} is played by \rif{hom}, which, upon formal differentiation of the flux, reads
\eqn{lineare2}
$$
\partial a(Dh)\colon D^2h=0\,.
$$
In turn, one would like to linearize this equation around a given point $x$, by freezing the coefficients as in
\eqn{lineare3}
$$
\partial a(Dh(x))\colon D^2h(y)
=[\partial a(Dh(x))-\partial a(Dh(y))]\colon D^2h(y)\,,
$$
and treating the right-hand side of \rif{lineare3} as a perturbation. The main difficulty in doing so is the possible degeneracy of $\partial a(Dh)$. Let us explain, at a heuristic level, why $1/(p-1)$ is exactly the H\"older exponent needed in \rif{assh} in order to accommodate such a linearization argument. Consider a solution $h$ to $-\di a(Dh)=0$ in the unit ball $\B_1$, in the degenerate case $s=0$, and assume that the right-hand side of \rif{assh}, written for $R=1$, does not exceed one. Fix $q\in (2,\infty)$ and a point $x \in \B_{1/2}$ such that $t:=\snr{Dh(x)}>0$. By \rif{assh}, we have
$$
\snr{Dh(y)-Dh(x)}\leq r^{1/(p-1)}
\qquad \mbox{for every } y\in B_r(x)\,, \quad r<1/4\,,
$$
and we want this quantity to be a small fraction of $t$, in such a way that the coefficients of equation \rif{lineare2} can be frozen as in \rif{lineare3}. This leads us to choose
\eqn{heur1}
$$
r=\kappa t^{p-1}
$$
with $\kappa$ being a small number. Indeed, with this choice we have
$$
\snr{Dh(y)-Dh(x)}\leq \kappa^{1/(p-1)}t
\qquad \mbox{for every } y\in B_r(x)\,,
$$
so that assumption \rif{assom} guarantees that
$$
t^{2-p}\snr{\partial a(Dh(y))-\partial a(Dh(x))}
$$
can be made as small as needed by choosing $\kappa$ sufficiently small, independently of $x$ and $t$. Notice that, by \rif{assa}, the matrix $t^{2-p}\partial a(Dh(x))$ is uniformly elliptic. At such a scale, standard linear $L^q$-estimates imply that
$$
\left(\mint_{B_{r/2}(x)}\snr{D^2h}^q\dy\right)^{1/q}
\leq \frac{ct}{r}=\frac{c}{\kappa t^{p-2}}\,.
$$
Notice that the last quantity blows up as $t$ approaches zero. On the other hand, differentiating $a(Dh)$ brings in precisely the factor needed to compensate for this loss, that is,
$\snr{Da(Dh)}\approx t^{p-2}\snr{D^2h}$ in $B_r(x)$. All in all, by \rif{heur1} the $L^q$-averages of $Da(Dh)$ over $B_{r/2}(x)$ are bounded by a multiple of
\eqn{heur2}
$$
t^{p-2}\cdot\frac{t}{r}=\frac{1}{\kappa}\,,
$$
a quantity that is independent of $t$, and that therefore remains bounded no matter how small $\snr{Dh(x)}$ is. In other words, the degeneracy of the equation is exactly compensated for when differentiating $a(Dh)$. A covering argument, together with the fact that $Da(Dh)=0$ a.e. on $\{Dh=0\}$, then yields that $Da(Dh)\in L^q_{\loc}$ for every $q<\infty$. Any H\"older exponent $\beta<1/(p-1)$ would instead lead to the choice $r=\kappa t^{1/\beta}$, thereby leaving a negative power of $t$, namely $t^{p-1-1/\beta}$, in \rif{heur2}, and the argument would break down exactly at those points where the equation degenerates.

The paper is organized as follows. In Section \ref{sec.pre} we collect notation and a few preliminary facts, including the aforementioned quadratic estimate. Section \ref{sec.hom} is devoted to homogeneous equations, and Section \ref{sec.comp} to the compactness argument leading to Theorem \ref{t.2}. The proof of Theorem \ref{t.1} is then given in Section \ref{sec.proof}. Finally, in Section~\ref{sec.lim} we prove the BMO
estimate stated in Theorem~\ref{t.bmo}.

\vspace{3mm}

{\bf Acknowledgments, use of AI, chronology.} This work was part of the first named author's proposal of the ERC project NEW, submitted in October 2024. Indeed, this work is supported by the European Research Council, through the ERC StG project NEW, nr.~101220121. The authors used LLMs to assist with language editing, presentation and streamlining of the proofs. The first version of this paper
(\href{https://arxiv.org/abs/2612.24265v1}{arXiv:2612.24265v1}, 28~pages)
was submitted to arXiv on 15~December 2026 at 11:27:39~UTC.
The 31-page version uploaded to
\href{https://www.researchgate.net/publication/419388746_Degenerate_Nonlinear_Calderon-Zygmund_theory}{ResearchGate}
on 16~December 2026 added Section~6, including the BMO estimate
(Theorem~4, p.~28). The timestamp in the ResearchGate viewer
for this file corresponds to 09:36:56~UTC that day.

\vspace{3mm}

{\bf Conflicts of interests.} The authors declare no conflict of interest. 

\vspace{3mm}

{\bf Data availability statement.} There are no data connected to this paper. 

\section{Preliminaries}\label{sec.pre}
 \subsection{Notation}\label{sec.not}
In the following, $c$ denotes a general constant larger than,
or equal to, one, possibly varying from line to line.
Specific occurrences will be denoted by $c_0,c_1,c_*$ or
the like. Relevant dependencies on parameters will be
emphasized by putting them in parentheses. For instance,
$c\equiv c(n,p)$ means that $c$ depends only on $n$ and $p$.
We shall use the shorthands
$$
\data \equiv (n,p,\Lambda) \qquad \mbox{and}\qquad
\datah \equiv (n,p,\Lambda,\omega(\cdot),c_H)\,,
$$
where the various quantities are those appearing in
\rif{assa}-\rif{assh}. We denote by $$B_{r}(x_0):=\{x \in \er^n \, \colon \, \snr{x-x_0}<r\}$$ the open ball with centre $x_0$ and radius $r>0$; when no ambiguity arises, we omit denoting the center, i.e., $B_r\equiv B_r(x_0)$; this happens in particular when several balls occurring in the same context share the same center. Balls centred at the origin will be denoted by $\B_r\equiv B_r(0)$. Finally, with $B$ being a given ball with radius $r$ and $\sigma$ being a positive number, we denote by $\sigma B$ the concentric ball with radius $\sigma r$, and we set $B/\sigma \equiv (1/\sigma)B$. With $\mathcal U \subset \er^n$ being a measurable subset with bounded positive measure $0<\snr{\mathcal U}<\infty$, and with $w \colon \mathcal U \to \er^k$, $k\geq 1$, being an integrable map, we denote by 
$$
(w)_{\mathcal U} \equiv \mint_{\mathcal U} w \dx := \frac{1}{\snr{\mathcal U}}\int_{\mathcal U} w \dx
$$
its integral average. As usual, with $\beta \in (0,1]$, we set
\eqn{holdersemi}
$$
[w]_{0,\beta;\mathcal U}:= \sup_{x,y \in \mathcal U, \, x\not= y} \frac{\snr{w(x)-w(y)}}{\snr{x-y}^{\beta}}\,.
$$
We shall often deal with vectors and matrices. The symbol $\langle \cdot, \cdot \rangle$ denotes the Euclidean scalar product in $\er^n$, while $\snr{\cdot}$ denotes the Euclidean norm, both for vectors and for matrices, that is, $\snr{\bA}^2= \sum_{i,k}\bA_{ik}^2$ and $\bA\colon \bB = \sum_{i,k}\bA_{ik}\bB_{ik}$ whenever $\bA, \bB \in \er^{n\times n}$. In particular, we have $\snr{\bA \xi}\leq \snr{\bA}\snr{\xi}$, $\snr{\bA\bB}\leq \snr{\bA}\snr{\bB}$ and $\snr{\tr \bA}\leq \sqrt{n}\, \snr{\bA}$ for every $\xi \in \er^n$. We denote by $\bI$ the identity matrix, by $\bA^{T}$ the transpose of $\bA$, by $\bA_{\sym}:=(\bA+\bA^{T})/2$ its symmetric part and by $\xi \otimes \zeta$ the matrix with entries $\xi_i\zeta_k$. We shall say that a matrix $\bA\in \er^{n\times n}$, not necessarily symmetric, is elliptic with constant $\Lambda_0\geq 1$ if
\eqn{ellmat}
$$
\frac{1}{\Lambda_0}\snr{\xi}^2 \leq \langle \bA\xi, \xi\rangle \quad \mbox{for every} \ \xi \in \er^n \qquad \mbox{and} \qquad \snr{\bA}\leq \Lambda_0\,.
$$
In this case, from $\frac{1}{\Lambda_0}\snr{\xi}^2\leq \snr{\bA\xi}\snr{\xi}$ it follows that $\bA$ is invertible, and that
\eqn{ellinv}
$$
\snr{\bA^{-1}\xi} \leq \Lambda_0\snr{\xi} \qquad \mbox{and}\qquad \snr{\bA^{-1}\bB} \leq \Lambda_0\snr{\bB}
$$
hold for every $\xi \in \er^n$ and $\bB \in \er^{n\times n}$; the second inequality follows by applying the first one to the columns of $\bB$. As for derivatives, when $X\colon \Omega \to \er^n$ is a vector field, $DX$ denotes the matrix with entries $(DX)_{ik}=\partial_{x_k}X_i$, so that $\di X = \tr DX$; similarly, $(\partial a)_{ik}=\partial_{z_k}a_i$. Accordingly, the chain rule reads as $Da(Dw)=\partial a(Dw)D^2w$ whenever $w$ is a sufficiently regular function. Finally, $p'=p/(p-1)$ denotes the conjugate exponent of $p$ and, for $t \in [1,n)$, we denote by $t^*:=nt/(n-t)$ the Sobolev conjugate exponent of $t$; in particular, $1^*=n/(n-1)$.
\subsection{Auxiliary results}\label{sec.aux} Here we collect a few tools that will be used throughout the paper. 
The next lemma is a version of the chain rule that is suited to our needs; see for instance \cite{lm07}. 
\begin{lemma}\label{l.2}
Let $G\colon \er^k\to \er^m$ be a Lipschitz map, which is of class $C^1$ in an open subset $\mathcal O\subset \er^k$, and let $w \in W^{1,2}_{\loc}(\Omega;\er^k)$. Then $G(w)\in W^{1,2}_{\loc}(\Omega;\er^m)$, and
\eqn{chain1}
$$
\snr{DG(w)} \leq [G]_{0,1;\er^k}\snr{Dw} \qquad \mbox{a.e. in} \ \Omega
$$
and
\eqn{chain2}
$$
DG(w) = \partial G(w)Dw\qquad \mbox{a.e. on} \ \{x \in \Omega\, \colon \, w(x)\in \mathcal O\}\,.
$$
\end{lemma}
\subsection{Scaling}\label{sec.scal} The basic ellipticity, growth and continuity properties of the equation in \rif{pde} are stable under rescaling. As for the
 latter, with $t>0$, we define
\eqn{scal1}
$$
a_t(z):=t^{1-p}a(tz)\,, \qquad s_t:=\frac{s}{t}\,,
\qquad \mbox{so that}\qquad
\partial a_t(z)=t^{2-p}\partial a(tz)\,.
$$
A direct computation shows that $a_t(\cdot)$ satisfies
\rif{assa}, \rif{azero} and \rif{assom} with $s$ replaced
by $s_t$ and with the same $\Lambda$ and $\omega(\cdot)$.
Moreover, if $h\in W^{1,p}(B_{\varrho})$ is a weak solution
to $-\di a_t(Dh)=0$ in $B_{\varrho}$, then $th$ solves
$-\di a(D(th))=0$ in the same ball. Applying \rif{assh}
to $th$ and dividing both sides by $t$, we conclude that
\rif{assh} holds for $h$ with $s$ replaced by $s_t$ and
with the same constant $c_H$. Summarizing, we have
\eqn{scalass}
$$
\left\{
\begin{array}{c}
\mbox{for every $t>0$ the vector field $a_t(\cdot)$ satisfies \rif{assa}, \rif{azero}, \rif{assom}}\\[3pt]
\mbox{and \rif{assh} with $s$ replaced by $s_t$, and with the same $\Lambda, \omega(\cdot)$ and $c_{H}$}
\end{array}
\right.
$$
(provided, of course, $a(\cdot)$ satisfies the corresponding assumption). We stress that this is a consequence of the assumptions made on the single vector field $a(\cdot)$. The advantage of the above scaling procedure is that on the sets
\eqn{annulus}
$$
\mathcal A_t:=\left\{z\in\er^n\,\colon\,
\frac12\leq \sqrt{\snr{z}^2+s_t^2}\leq 2\right\}
$$
the vector fields $a_t(\cdot)$ are uniformly elliptic
and their Jacobians are equicontinuous, with constants
and modulus of continuity independent of $t$. Indeed, by \rif{annulus} and \rif{assa}, applied to $a_t(\cdot)$,
we have
\eqn{annell}
$$
\snr{\partial a_t(z)} \leq \Lambda_0
\qquad \mbox{and}\qquad
\frac{1}{\Lambda_0}\snr{\xi}^2
\leq \langle \partial a_t(z)\xi, \xi\rangle\,,
\qquad \mbox{where} \ \ \Lambda_0:=2^{p-2}\Lambda
$$
for every $z\in\mathcal A_t$ and $\xi\in\er^n$. Moreover,
assuming \rif{assom}, we have
\eqn{anncont}
$$
\snr{\partial a_t(z_1)-\partial a_t(z_2)}
\leq \omega_0(\snr{z_1-z_2})\,,
\qquad \mbox{where} \ \ 
\omega_0(\varrho):=4^{p-2}\omega(\min\{2\varrho,1\})\,,
$$
for every $z_1,z_2\in\mathcal A_t$ and $t>0$. Indeed,
if $z_1,z_2\in\mathcal A_t$, then
$$
\sqrt{\snr{z_1}^2+\snr{z_2}^2+s_t^2}
\leq 2\sqrt{2}\leq 4
\qquad \mbox{and}\qquad
\snr{z_1}+\snr{z_2}+s_t\geq \frac12\,,
$$
so that
$$
\frac{\snr{z_1-z_2}}{\snr{z_1}+\snr{z_2}+s_t}
\leq \min\{2\snr{z_1-z_2},1\}\,.
$$
Estimate \rif{anncont} now follows from \rif{assom},
written for $a_t(\cdot)$, as $p>2$ and $\omega(\cdot)$
is non-decreasing.
\begin{remark}\label{r.3}
Under assumption \rif{assa}, the equicontinuity property
in \rif{anncont} is actually equivalent to \rif{assom}.
Indeed, assume that $a(\cdot)$ satisfies \rif{assa} and
that there exists a modulus of continuity
$\tilde\omega(\cdot)$ such that
$$
\snr{\partial a_t(z_1)-\partial a_t(z_2)}
\leq \tilde\omega(\snr{z_1-z_2})
$$
holds whenever $z_1,z_2\in\mathcal A_t$ and $t>0$.
Take $z_1,z_2\in\er^n$ such that
$d:=\snr{z_1}+\snr{z_2}+s>0$, and set
$\delta:=\snr{z_1-z_2}/d$. If $\delta\leq 1/4$, then
$$
2(\min\{\snr{z_1},\snr{z_2}\}+s)
=d+s-\snr{\snr{z_1}-\snr{z_2}}
\geq d-\snr{z_1-z_2}\geq \frac{3d}{4}\,.
$$
Since $\sqrt{\snr{z_i}^2+s^2}\geq
(\snr{z_i}+s)/\sqrt{2}$, taking $t:=d/2$ we find
$$
\frac12\leq \frac{3}{4\sqrt{2}}
\leq \frac{\sqrt{\snr{z_i}^2+s^2}}{t}\leq 2
\qquad \mbox{for } i\in\{1,2\}\,,
$$
that is, $z_i/t\in\mathcal A_t$ for $i\in\{1,2\}$.
Therefore, as
$d\leq \sqrt{3}\sqrt{\snr{z_1}^2+\snr{z_2}^2+s^2}$,
we obtain
\begin{align*}
\snr{\partial a(z_1)-\partial a(z_2)}
&=t^{p-2}\snr{\partial a_t(z_1/t)-\partial a_t(z_2/t)}\\
&\leq t^{p-2}\tilde\omega(2\delta) \leq (\snr{z_1}^2+\snr{z_2}^2+s^2)^{\frac{p-2}{2}}
\,\tilde\omega(2\delta)\,.
\end{align*}
If, instead, $\delta>1/4$, then \rif{assa}$_1$
directly gives
$$
\snr{\partial a(z_1)-\partial a(z_2)}
\leq 2\Lambda
(\snr{z_1}^2+\snr{z_2}^2+s^2)^{\frac{p-2}{2}} \leq 8\Lambda\delta
(\snr{z_1}^2+\snr{z_2}^2+s^2)^{\frac{p-2}{2}}\,.
$$
In any case, \rif{assom} holds with
$\omega(\varrho):=\tilde\omega(2\varrho)+8\Lambda\varrho$.

As a consequence, \rif{assom} is satisfied whenever
$a\in C^{1}(\er^n;\er^n)$ is positively $(p-1)$-homogeneous
and $s=0$. Indeed, in this case $a_t\equiv a$ for every
$t>0$, and $\mathcal A_t\equiv\{z\in\er^n\,\colon\,
1/2\leq\snr{z}\leq 2\}$ is a compact set, where
$\partial a(\cdot)$ is uniformly continuous. This covers
the model case $a(z)=\snr{z}^{p-2}z$. Another example
is given by the nondegenerate vector field
$a(z)=(\snr{z}^2+s^2)^{\frac{p-2}{2}}z$, for which
$a_t(z)=(\snr{z}^2+s_t^2)^{\frac{p-2}{2}}z$.
See \rif{bcont} below.
\end{remark}
We finally consider scalings in the independent variable. Let $B_{r}(x_0)\subset \er^n$ be a ball, $t>0$, and let $u \in W^{1,p}(B_r(x_0))$ be an energy solution to $-\di a(Du)=\mu$ in $B_r(x_0)$ with $\mu \in L^1(B_r(x_0))$. Changing variables in the weak formulation, it follows that the function
\eqn{scal3}
$$
\tilde u(y):= \frac{u(x_0+ry)}{rt}\,, \qquad y \in \B_1\,,
$$
is a weak solution to
\eqn{scal4}
$$
-\di a_t(D\tilde u)=\tilde \mu \quad \mbox{in} \ \B_1\,, \qquad \mbox{where} \ \ \tilde \mu(y):=\frac{r}{t^{p-1}}\, \mu(x_0+ry)\,.
$$
Moreover, we have
\eqn{scal5}
$$
a_t(D\tilde u(y)) = \frac{a(Du(x_0+ry))}{t^{p-1}} \qquad \mbox{and}\qquad Da_t(D\tilde u)(y)=\frac{r}{t^{p-1}}\, Da(Du)(x_0+ry)\,,
$$
the second identity being meaningful whenever $a(Du)$ is weakly differentiable. 
\subsection{Monotonicity and the inverse of \texorpdfstring{$a(\cdot)$}{a}}\label{sec.mon}
\begin{lemma}\label{l.4}
Let $a\in C^1(\er^n;\er^n)$ be a vector field satisfying \trif{assa}-\trif{azero} with $p>2$. Then
\eqn{mon1}
$$
 c_0(\snr{z_1}^2+\snr{z_2}^2+s^2)^{\frac{p-2}{2}}\snr{z_1-z_2}^2 \leq \langle a(z_1)-a(z_2), z_1-z_2\rangle
$$
and
\eqn{mon2}
$$
c_0(\snr{z_1}^2+\snr{z_2}^2+s^2)^{\frac{p-2}{2}}\snr{z_1-z_2}\leq \snr{a(z_1)-a(z_2)} \leq \Lambda(\snr{z_1}^2+\snr{z_2}^2+s^2)^{\frac{p-2}{2}}\snr{z_1-z_2}
$$
hold whenever $z_1, z_2 \in \er^n$, where
$c_0\equiv c_0(p,\Lambda)>0$. Choosing $c_0$
sufficiently small, we also have
\eqn{mon5}
$$
c_0\snr{z_1-z_2}^{p-1}\leq \snr{a(z_1)-a(z_2)}
\qquad \mbox{and}\qquad
c_0\snr{z_1-z_2}^{p}\leq
\langle a(z_1)-a(z_2),z_1-z_2\rangle
$$
and
\eqn{mon3}
$$
c_0\snr{z}^{p-1}\leq \snr{a(z)}
\leq \Lambda(\snr{z}^2+s^2)^{\frac{p-2}{2}}\snr{z}
\leq 2^{p-2}\Lambda(\snr{z}^{p-1}+s^{p-1})
$$
for every $z\in\er^n$. Moreover, $a(\cdot)$ is a homeomorphism of $\er^n$ onto itself, with
\eqn{holdinv}
$$
\snr{a^{-1}(\zeta_1)-a^{-1}(\zeta_2)} \leq \left(\frac{\snr{\zeta_1-\zeta_2}}{c_0}\right)^{\frac{1}{p-1}} \qquad \mbox{for every} \ \zeta_1, \zeta_2 \in \er^n\,,
$$
and its inverse $a^{-1}(\cdot)$ is of class $C^1$ in the open set
\eqn{os}
$$
\mathcal O_s:=\{a(z) \, \colon \, z \in \er^n, \ \snr{z}+s>0\}\,, \quad \mbox{with} \quad \partial (a^{-1})(a(z))=[\partial a(z)]^{-1}\,.
$$
\end{lemma}
\begin{proof}
Estimates \rif{mon1}-\rif{mon3} are standard consequences
of \rif{assa}-\rif{azero}; see for instance
\cite[Section 2.2]{AKM} and \cite[Section 2.1]{DKM}.
By \rif{mon5} the map $a(\cdot)$ is injective, while
\rif{mon3} implies that its image is closed in $\er^n$.
Moreover, by \rif{assa}$_2$, the matrix $\partial a(z)$
is invertible whenever $\snr{z}+s>0$. Therefore, by
the inverse function theorem, the set
$a(\er^n\setminus\{0\})$ is open. On the other hand,
by injectivity and \rif{azero}, we have
$a(\er^n\setminus\{0\})=a(\er^n)\setminus\{0\}$,
so that this set is also relatively closed in
$\er^n\setminus\{0\}$. As $n\geq 2$, the latter set
is connected and therefore $a(\cdot)$ is onto.
Estimate \rif{holdinv} now follows from \rif{mon5},
while \rif{os} follows from the inverse function theorem.
\end{proof}

Notice that $\mathcal O_s=\er^n$ when $s>0$, while
$\mathcal O_0=\er^n\setminus\{0\}$.

\subsection{The basic quadratic estimate}\label{sec.quad}
A starting point of our analysis is the following
quadratic estimate. For vector fields with radial structure,
including the model case \rif{plap}, a fundamental result
in this direction was obtained by Cianchi and Maz'ya
\cite[Theorem~2.1]{CM}. See also \cite{cm20}. The following version, established
in \cite{DKM}, requires no symmetry assumption on the
matrix $\partial a(\cdot)$ and allows for an arbitrary
constant vector $a_0\in\er^n$ in \rif{quadest}.

\begin{proposition}[\cite{DKM}]\label{p.1}
Let $u\in W^{1,p}_{\loc}(\Omega)$ be a weak solution to \trif{pde}, under assumptions \trif{assa}-\trif{azero} with $p>2$, and let $\mu \in L^{2}_{\loc}(\Omega)$. Then $a(Du)\in W^{1,2}_{\loc}(\Omega;\er^n)$ and the estimate 
\eqn{quadest}
$$
\left(\mint_{B_{R}}\snr{Da(Du)}^{2}\dx\right)^{1/2} \leq \frac{c}{R}\mint_{B_{2R}}\snr{a(Du)-a_0}\dx + c\left(\mint_{B_{2R}}\snr{\mu}^{2}\dx\right)^{1/2} 
$$
holds whenever $B_{R}\Subset B_{2R}\Subset \Omega$ are concentric balls and $a_0\in \er^n$, where $c\equiv c(\data)$. 
\end{proposition}
\begin{proof}
We apply \cite[Theorem~4]{DKM} with $\gamma=2$ and
$\delta=1$. Notice first that, in view of \rif{assa},
\rif{azero} and \rif{mon2}, the vector field $a(\cdot)$
satisfies the structural assumptions in \cite[(1.2)]{DKM},
with $\Lambda$ replaced by $2\Lambda$.
It remains to observe that $u$ is locally a SOLA in the
sense of \cite[Definition~1.2]{DKM}.
Indeed, fix a ball $B_{2R}\Subset B\Subset\Omega$
and take a sequence $\{\mu_j\}\subset C^{\infty}_0(B)$
converging to $\mu$ in $L^2(B)$. Let $u_j\in u+W^{1,p}_0(B)$ be the unique
weak solution to $-\di a(Du_j)=\mu_j$ in $B$.
Testing the difference of the equations with $u_j-u$,
and using \rif{mon5}, H\"older's and Poincar\'e's
inequalities, we obtain
$$
c_0\nr{Du_j-Du}_{L^p(B)}^p
\leq \nr{\mu_j-\mu}_{L^2(B)}\nr{u_j-u}_{L^2(B)}
\leq c(B,n,p)\nr{\mu_j-\mu}_{L^2(B)}
\nr{Du_j-Du}_{L^p(B)}\,.
$$
It follows that $u_j\to u$ strongly in $W^{1,p}(B)$.
As $\mu_j\to\mu$ strongly in $L^2(B)$, all the
requirements in \cite[Definition~1.2]{DKM} are met,
and the assertion follows.
\end{proof}
A crucial feature of \rif{quadest} is that $a_0\in\er^n$
is arbitrary and the constant $c$ is independent of both
$a_0$ and $s$. This allows us to apply \rif{quadest} also
on balls where $a(Du)$ is close to a large constant vector.
Moreover, by \rif{scalass}, Proposition \ref{p.1} applies
to all the rescaled vector fields $a_t(\cdot)$, with
constants independent of $t>0$.

\section{Homogeneous equations}\label{sec.hom}
The aim of this section is to make rigorous the heuristic argument of Section \ref{sec.heur} and to prove that the flux of a solution $h$ to the homogeneous equation \rif{hom} has derivatives that are integrable with every finite exponent, with a bound involving only the oscillations of $a(Dh)$. We start with a linear estimate, that applies wherever the gradient of the solution varies little with respect to its size. 

 The following lemma is a standard perturbative version of the
classical Calder\'on-Zygmund estimates for equations in
nondivergence form. It follows by the argument used in
\cite[proof of Lemma~9.16]{GT}, observing that the smallness
condition \rif{lin1} suffices to carry out the perturbation
argument. See for instance \cite[Chapter 10]{Gi}. 

\begin{lemma}\label{l.6}
Let $q \in (2,\infty)$ and $\Lambda_0\geq 1$. There exist constants $\eta_q \in (0,1)$ and $c\geq 1$, both depending only on $n,\Lambda_0$ and $q$, such that the following holds: if $B_r\subset \er^n$ is a ball, $\bM_0 \in \er^{n\times n}$ is a constant matrix which is elliptic with constant $\Lambda_0$ in the sense of \trif{ellmat}, $\bM\colon B_r \to \er^{n\times n}$ is a measurable matrix field such that
\eqn{lin1}
$$
\nr{\bM-\bM_0}_{L^{\infty}(B_r)}\leq \eta_q\,,
$$
and $w \in W^{1,2}(B_r)\cap W^{2,2}_{\loc}(B_r)$ satisfies
$$
\bM\colon D^2w=0 \qquad \mbox{a.e. in} \ B_r\,,
$$
then
\eqn{lin3}
$$
\left(\mint_{B_{r/2}}\snr{D^2w}^q\dx\right)^{1/q} \leq \frac{c}{r} \left(\mint_{B_{r}}\snr{Dw-z_0}^2\dx\right)^{1/2}
$$
holds for every $z_0 \in \er^n$.
\end{lemma}
\begin{remark}\label{r.4}
We shall apply Lemma \ref{l.6} to the homogeneous equation
$-\di a(Dh)=0$ written in nondivergence form and suitably
rescaled in the gradient variable. More precisely, we shall
take
$$
\bM\equiv \partial a_t\left(\frac{Dh}{t}\right)
=t^{2-p}\partial a(Dh)
$$
for a suitable $t>0$, in the region where $Dh/t$ belongs
to the set $\mathcal A_t$ defined in \rif{annulus}.
The relevant ellipticity constant is therefore the one
appearing in \rif{annell}, that is
\eqn{fixell}
$$
\Lambda_0\equiv 2^{p-2}\Lambda\,.
$$
With this choice, for every $q \in (2,\infty)$,
Lemma \ref{l.6} provides a number
$\eta_q\equiv \eta_q(\data,q)$. Recalling the definition
of the modulus of continuity $\omega_0(\cdot)$ in
\rif{anncont}, we then fix once and for all a number
\eqn{fixtheta}
$$
\theta_q\equiv \theta_q(n,p,\Lambda,\omega(\cdot),q)
\in (0,1/4]\qquad \mbox{such that} \qquad
\omega_0(\theta_q)\leq \eta_q\,.
$$
In particular, by \rif{anncont}, we have
$$
\snr{\partial a_t(z_1)-\partial a_t(z_2)}
\leq \eta_q
$$
whenever $z_1,z_2\in\mathcal A_t$ and
$\snr{z_1-z_2}\leq\theta_q$, uniformly in $t>0$.
This is the only quantitative information on the modulus
of continuity $\omega(\cdot)$ that is used in this section.
\end{remark}

The main result of this section is the following:
\begin{proposition}\label{p.2}
Let $a \in C^{1}(\er^n;\er^n)$ be a vector field satisfying \trif{assa}, \trif{azero} and \trif{assom} with $p>2$, and let $h \in W^{1,p}(\B_1)$ be a weak solution to $-\di a(Dh)=0$ in $\B_1$ such that
\eqn{hom1}
$$
\nr{Dh}_{L^{\infty}(\B_{3/4})} +  [Dh]_{0,\frac 1{p-1};\B_{3/4}} \leq c_{H}\left(\mint_{\B_1}\snr{Dh}^p\dx\right)^{1/p} + c_H s \,.
$$
If $a_0 \in \er^n$ is such that
\eqn{hom2}
$$
\left(\mint_{\B_1}\snr{a(Dh)-a_0}^2\dx\right)^{1/2} \leq 1\,,
$$
then, for every $q \in (2,\infty)$, we have
\eqn{hom3}
$$
\left(\mint_{\B_{1/2}}\snr{Da(Dh)}^q\dx\right)^{1/q} \leq c\,,
$$
where $c\equiv c(\datah,q)$. In particular, the constant $c$ is independent of $s$ and $a_0$.
\end{proposition}
Notice that in Proposition \ref{p.2} we are not requiring that the vector field $a(\cdot)$ satisfies assumption \rif{assh} - that is, that the H\"older gradient estimate holds for any solution - but only that the specific solution $h$ under consideration satisfies the corresponding estimate on $\B_1$, i.e., \rif{hom1}. This will be important in the proof of Lemma \ref{p.3} below, where Proposition \ref{p.2} will be applied to vector fields obtained via a limiting procedure. The proof combines a few ideas already used in nonlinear
potential theory, as for instance those introduced in
\cite{km13}, where quantitative regularity information on
the gradient allows one to turn integral bounds into uniform
bounds on smaller balls. See Step 1 in the proof below.
See also the linearization methods in \cite{km18}.
\begin{proof}[Proof of Proposition \ref{p.2}]
By Proposition \ref{p.1}, we have $a(Dh)\in W^{1,2}_{\loc}(\B_1;\er^n)$, so that the left-hand side in \rif{hom3} is meaningful. In the following, all the constants denoted by $c$ will depend only on $\datah$ and $q$. With $a_0$ as in \rif{hom2}, we let
$$
z_0:=a^{-1}(a_0)\qquad \mbox{and}\qquad
T:=\sqrt{\snr{z_0}^2+s^2}\,,
$$
where $a^{-1}(\cdot)$ is the inverse of $a(\cdot)$,
provided by Lemma \ref{l.4}. By \rif{mon2} and
\rif{mon5}, recalling that $p>2$, we have
$$
\snr{a(Dh)-a_0} = \snr{a(Dh)-a(z_0)} \geq c_0 \max\left\{\snr{Dh-z_0}^{p-1}, T^{p-2}\snr{Dh-z_0}\right\}
$$
and therefore \rif{hom2} implies
\eqn{hom4}
$$
\left(\mint_{\B_1}\snr{Dh-z_0}^{2(p-1)}\dx\right)^{\frac{1}{2(p-1)}} \leq c \qquad \mbox{and}\qquad T^{p-2}\left(\mint_{\B_1}\snr{Dh-z_0}^{2}\dx\right)^{\frac 12} \leq \frac{1}{c_0}\,.
$$
As $p< 2(p-1)$ by $p>2$, the first inequality in \rif{hom4} gives $\nr{Dh}_{L^p(\B_1)}\leq c(1+\snr{z_0})$, and this, together with \rif{hom1}, yields
\eqn{hom5}
$$
\nr{Dh}_{L^{\infty}(\B_{3/4})} +  [Dh]_{0,\frac 1{p-1};\B_{3/4}} +s\leq c_1(1+T)\,,
$$
for a constant $c_1\equiv c_1(n,p,\Lambda,c_{H})\geq 1$. In particular, both $Dh$ and $a(Dh)$ are continuous in $\B_{3/4}$, and the set
$$
\mathcal U:=\{x \in \B_{3/4}\, \colon \, \snr{Dh(x)}+s>0\}
$$
is open. We now show that
\eqn{hom6}
$$
h \in W^{2,2}_{\loc}(\mathcal U)\,, \qquad \mbox{with} \quad \begin{cases}
\ Da(Dh) = \partial a(Dh)D^2h \\[3pt]
\ \partial a(Dh)\colon D^2h=0
\end{cases}
\quad \mbox{a.e. in} \ \mathcal U\,.
$$
Indeed, let $x_1 \in \mathcal U$, so that $a(Dh(x_1))$ belongs to the open set $\mathcal O_s$ defined in \rif{os}. By continuity, we can find a radius $r_1>0$ and an open set $\mathcal V\Subset \mathcal O_s$ such that $B_{r_1}(x_1)\subset \mathcal U$ and $a(Dh(x))\in \mathcal V$ for every $x \in B_{r_1}(x_1)$. We then take $\phi \in C^{\infty}_{0}(\mathcal O_s)$ such that $\phi \equiv 1$ on $\mathcal V$. By Lemma \ref{l.4}, the map $G:=\phi\, a^{-1}$, extended by zero outside $\mathcal O_s$, belongs to $C^{1}(\er^n;\er^n)$ and has bounded derivatives, and $Dh=G(a(Dh))$ holds in $B_{r_1}(x_1)$. The standard chain rule then gives $Dh\in W^{1,2}(B_{r_1}(x_1);\er^n)$, with $D^2h= [\partial a(Dh)]^{-1}Da(Dh)$, where we have used \rif{os} again. This proves the first assertion in \rif{hom6} and the first identity displayed there. The second one follows by taking traces, as $D^2h$ is a symmetric matrix and $\tr Da(Dh)= \di a(Dh)=0$.

We now distinguish two cases, depending on the size of $T$ with respect to a threshold $T_0\equiv T_0(\datah, q)\geq 1$, that will be determined in Step 1 below, display \rif{tt00}. 

{\em Step 1: The case $T>T_0$.} By \rif{hom5}, when $T\geq 1$ we have 
\eqn{holly}
$$[Dh]_{0,\frac{1}{p-1};\B_{3/4}}\leq 2c_1T.$$ With $\theta_q$ being the number fixed in \rif{fixtheta}, we set
\eqn{tt00}
$$
r_0:=\min\left\{\frac{1}{24}, \left(\frac{\theta_q}{4c_1}\right)^{p-1}\right\}\,, \qquad T_0:=\max\left\{1, \left(\frac{4}{c_0\theta_qr_0^{n/2}}\right)^{\frac{1}{p-1}}\right\}\,,
$$
and we prove that
\eqn{hom7}
$$
T>T_0 \ \Longrightarrow \ \snr{Dh(x)-z_0}\leq \theta_qT \quad \mbox{for every} \ x \in \B_{2/3}\,.
$$
Indeed, assume that there exists $x \in \B_{2/3}$ such that $\snr{Dh(x)-z_0}> \theta_qT$. Then $B_{r_0}(x)\subset \B_{3/4}$ and, for every $y \in B_{r_0}(x)$, by \rif{holly} we have 
$$\snr{Dh(y)-Dh(x)}\leq 2c_1Tr_0^{\frac{1}{p-1}}\leq \frac{\theta_qT}{2},$$ so that $\snr{Dh(y)-z_0}> \theta_qT/2.$ Recalling \rif{hom4}$_2$, we then have
$$
\frac{\theta_qT}{2}\, r_0^{n/2} \leq \left(\mint_{\B_1}\snr{Dh-z_0}^{2}\dx\right)^{\frac 12} \leq \frac{T^{2-p}}{c_0}\,,
$$
that is $T^{p-1}\leq 2/(c_0\theta_qr_0^{n/2})$, and therefore $T\leq T_0$. This proves \rif{hom7}. Let us now assume that $T>T_0$. By \rif{hom7}, and as $\theta_q\leq 1/4$, we have
\eqn{hom8}
$$
\frac{3T}{4} \leq \sqrt{\snr{Dh(x)}^2+s^2}
\leq \frac{5T}{4}
\qquad \mbox{for every} \ x \in \B_{2/3}\,.
$$
In particular, $\B_{2/3}\subset \mathcal U$, and \rif{hom6} holds in $\B_{2/3}$. We consider the vector field $a_T(\cdot)$ and the set $\mathcal A_T$ defined in \rif{scal1} and \rif{annulus}, respectively, with the choice $t\equiv T$. As $\sqrt{\snr{z_0}^2/T^2+s_T^2}=1$, by \rif{hom8}
both $z_0/T$ and $Dh(x)/T$ belong to $\mathcal A_T$,
for every $x \in \B_{2/3}$. Setting
$$
\bM(x):= \partial a_T\left(\frac{Dh(x)}{T}\right)=T^{2-p}\partial a(Dh(x))\qquad \mbox{and}\qquad \bM_0:=\partial a_T\left(\frac{z_0}{T}\right)\,,
$$
by \rif{annell}, \rif{anncont}, \rif{hom7} and \rif{fixtheta}, we have that $\bM_0$ is elliptic with the constant in \rif{fixell} and that
$$
\nr{\bM-\bM_0}_{L^{\infty}(\B_{2/3})} \leq \omega_0(\theta_q) \leq \eta_q\,.
$$
Moreover, \rif{hom6}$_2$ gives $\bM\colon D^2h=0$ a.e. in $\B_{2/3}$. We now cover $\B_{1/2}$ with a finite family of balls $\{B_{1/24}(x_i)\}_{i\leq N}$ such that $x_i \in \B_{1/2}$ and $N\equiv N(n)$; notice that $B_{1/12}(x_i)\subset \B_{2/3}$. Lemma \ref{l.6}, applied on $B_{1/12}(x_i)$ with $w\equiv h$ and with $z_0$ being the vector defined above, gives
\begin{flalign*}
\left(\mint_{B_{1/24}(x_i)}\snr{D^2h}^q\dx\right)^{1/q} & \stackleq{lin3} c \left(\mint_{B_{1/12}(x_i)}\snr{Dh-z_0}^2\dx\right)^{1/2}\\
& \ \leq \ c \left(\mint_{\B_1}\snr{Dh-z_0}^2\dx\right)^{1/2} \stackleq{hom4} c\, T^{2-p}\,.
\end{flalign*}
On the other hand, by \rif{hom6}$_1$, \rif{assa}$_1$ and \rif{hom8}, we have $$\snr{Da(Dh)}\leq \Lambda(\snr{Dh}^2+s^2)^{\frac{p-2}{2}}\snr{D^2h}\leq \Lambda(2T)^{p-2}\snr{D^2h}$$ a.e. in $\B_{2/3}$. Merging the content of the last two inequalities, and summing up over $i \in \{1, \ldots, N\}$, we conclude with
$$
\mint_{\B_{1/2}}\snr{Da(Dh)}^q\dx \leq c\, T^{(p-2)q}\sum_{i=1}^{N}\mint_{B_{1/24}(x_i)}\snr{D^2h}^q\dx \leq c\,,
$$
that is \rif{hom3}. 

{\em Step 2: The case $T\leq T_0$.} This is the case when the degeneracy of the equation comes into play. By \rif{hom5} we now have
\eqn{hom9}
$$
 \nr{Dh}_{L^{\infty}(\B_{3/4})} +  [Dh]_{0,\frac 1{p-1};\B_{3/4}} +s \leq K_q:=c_1(1+T_0)\,,
$$
and $K_q \equiv K_q(\datah, q)\geq 1$. We set
\eqn{hom10}
$$
\kappa:= \frac{1}{10}\min\left\{\frac{1}{4K_q^{p-1}}, \left(\frac{\theta_q}{K_q}\right)^{p-1}\right\}\,,
$$
and, for every $x \in \B_{1/2}\cap \mathcal U$, we define
$$
t_x:=\sqrt{\snr{Dh(x)}^2+s^2}
\qquad \mbox{and}\qquad
r_x:=\kappa\, t_x^{p-1}\,.
$$
By \rif{hom9} we have $0<t_x\leq K_q$, and therefore \rif{hom10} implies $10r_x\leq 1/4$, so that $B_{10r_x}(x)\subset \B_{3/4}$. Moreover, using again \rif{hom9}-\rif{hom10}, for every $y \in B_{10r_x}(x)$ we have
\eqn{hom11}
$$
\snr{Dh(y)-Dh(x)} \stackleq{hom9} K_q(10r_x)^{\frac{1}{p-1}} = K_q(10\kappa)^{\frac{1}{p-1}}t_x \stackleq{hom10} \theta_qt_x\,.
$$
This is the point where the exponent $1/(p-1)$ plays its role: the size of the oscillations of $Dh$ in $B_{10r_x}(x)$ is proportional to $t_x$, with a constant which is independent of $t_x$. See the heuristic explanation in Section \ref{sec.heur}. Since $\theta_q\leq 1/4$, from \rif{hom11} it follows that
\eqn{hom12}
$$
\frac{3t_x}{4} \leq \sqrt{\snr{Dh(y)}^2+s^2}
\leq \frac{5t_x}{4}
\qquad \mbox{for every} \ y \in B_{10r_x}(x)\,,
$$
so that $B_{10r_x}(x)\subset \mathcal U$, and we can argue as in Step 1, this time using the vector field $a_{t_x}(\cdot)$. Specifically, we set
$$
\bM(y):= \partial a_{t_x}\left(\frac{Dh(y)}{t_x}\right)=t_x^{2-p}\partial a(Dh(y))\qquad \mbox{and}\qquad \bM_0:=\partial a_{t_x}\left(\frac{Dh(x)}{t_x}\right)\,.
$$
By \rif{hom12}, we have that $Dh(y)/t_x \in \mathcal A_{t_x}$ for every $y \in B_{10r_x}(x)$, and therefore \rif{annell}, \rif{anncont}, \rif{hom11} and \rif{fixtheta} imply that $\bM_0$ is elliptic with the constant in \rif{fixell} and that $$
\nr{\bM-\bM_0}_{L^{\infty}(B_{10r_x}(x))} \leq \omega_0(\theta_q) \leq \eta_q.
$$ 
Moreover, \rif{hom6} gives $\bM\colon D^2h=0$ a.e. in $B_{10r_x}(x)$. We can therefore apply Lemma \ref{l.6} on $B_{10r_x}(x)$, this time with the choice $z_0\equiv 0$ in \rif{lin3}. Using also \rif{hom12}, we obtain
$$
\left(\mint_{B_{5r_x}(x)}\snr{D^2h}^q\dy\right)^{1/q} \leq \frac{c}{r_x} \left(\mint_{B_{10r_x}(x)}\snr{Dh}^2\dy\right)^{1/2}\leq \frac{c\, t_x}{r_x}\,.
$$
As in Step 1, \rif{hom6}$_1$, \rif{assa}$_1$ and \rif{hom12} give $\snr{Da(Dh)}\leq \Lambda(2t_x)^{p-2}\snr{D^2h}$ a.e. in $B_{10r_x}(x)$, so that, recalling the definition of $r_x$, we conclude with
\eqn{hom13}
$$
\left(\mint_{B_{5r_x}(x)}\snr{Da(Dh)}^q\dy\right)^{1/q} \leq \frac{c\, t_x^{p-1}}{r_x} = \frac{c}{\kappa}\,.
$$
This is the rigorous counterpart of \rif{heur2}. We now use Vitali's covering lemma to extract from the family $\{B_{r_x}(x)\}_{x \in \B_{1/2}\cap\, \mathcal U}$ an at most countable subfamily $\{B_i\}$ of mutually disjoint balls such that 
$$\B_{1/2}\cap \mathcal U\subset \bigcup_i 5B_i.$$ 
As the balls $B_i$ are mutually disjoint and contained in $\B_{3/4}$, from \rif{hom13} it follows that
\eqn{hom14}
$$
\int_{\B_{1/2}\cap\, \mathcal U}\snr{Da(Dh)}^q\dx \leq \sum_{i}\int_{5B_i}\snr{Da(Dh)}^q\dx  \leq \frac{c}{\kappa^q}\sum_{i}\snr{5B_i} \leq  \frac{c\, 5^n}{\kappa^q}\snr{\B_{3/4}}\,.
$$
It remains to consider the set $\B_{1/2}\setminus \mathcal U$, which is non-empty only when $s=0$. On this set we have $Dh= 0$, and therefore $a(Dh)=0$ by \rif{azero}. Since $a(Dh)\in W^{1,2}_{\loc}(\B_1;\er^n)$, by locality of gradients we conclude that $Da(Dh)=0$ a.e. on $\B_{1/2}\setminus \mathcal U$. This fact and \rif{hom14} imply \rif{hom3}, with $c\equiv c(\datah,q)$, and the proof is complete.
\end{proof}

\section{The second-order \texorpdfstring{$p$}{p}-harmonic
approximation}\label{sec.comp}
The core result of this section is Lemma \ref{p.3} below, which can be viewed as a sort of $L^q$-harmonic type approximation lemma of second order, and whose proof also yields Theorem \ref{t.2}. More precisely, we prove via a compactness argument that, for every $q \in (2,\infty)$, if the oscillation of $a(Du)$ is under control in a ball, and if $\mu$ is sufficiently small, then $Da(Du)$ is close in $L^2$, on the concentric ball of half the radius, to a map whose $L^q$-average is bounded independently of the degree of approximation required. The proof will split into two cases, according to the occurrence of a degenerate and a non-degenerate regime. 
\subsection{Two identities}\label{sec.ids} We start with two elementary facts, that will be combined in the proof of Lemma \ref{p.3} below. The first one is a classical identity, expressing the fact that the quantity $\tr(DX\, DY) - \di X\, \di Y$ is a null Lagrangian.
\begin{lemma}\label{l.7} Let $\mathcal U \subset \er^n$ be an open subset and $X, Y \in W^{1,2}_{\loc}(\mathcal U;\er^n)$. Then
\eqn{nullid}
$$
\int_{\mathcal U} \phi \left[ \tr(DX\, DY) - \di X\, \di Y\right]\dx = - \int_{\mathcal U} \langle (DY)X- (\di Y)X, D\phi\rangle \dx
$$
holds for every $\phi \in C^{\infty}_{0}(\mathcal U)$.
\end{lemma}
\begin{proof}
For smooth vector fields the assertion follows from
\cite[Lemma 4.1, (4.1)]{AC}, upon multiplying the identity
therein by $\phi$ and integrating by parts.
The general case follows by a standard mollification
argument, since all the products appearing in
\rif{nullid} converge in $L^1_{\loc}(\mathcal U)$.
\end{proof}
The second one is an algebraic fact, extending the
inequality in \cite[proof of Lemma~4.5, (4.28)]{AKM}
to the case of two possibly different elliptic matrices,
one of which is not necessarily symmetric. The argument
is essentially the one already used in
\cite[proof of Proposition~3.2, (3.8)]{DKM}.
\begin{lemma}\label{l.8} Let $\bA, \bB, \bS \in \er^{n\times n}$ be such that $\bB$ and $\bS$ are symmetric and
$$
\Lambda_{\bA}^{-1}\snr{\xi}^2 \leq \langle \bA\xi,\xi\rangle \qquad \mbox{and}\qquad \Lambda_{\bB}^{-1}\snr{\xi}^2 \leq \langle \bB\xi,\xi\rangle
$$
hold for every $\xi \in \er^n$, where $\Lambda_{\bA}, \Lambda_{\bB}$ are positive constants. Then
$$
\tr(\bA\bS\bB\bS) \geq \frac{1}{\Lambda_{\bA}\Lambda_{\bB}}\snr{\bS}^2\,.
$$
\end{lemma}
\begin{proof}
Let $\{e_1,\ldots,e_n\}$ be an orthonormal basis of
eigenvectors of $\bB$, with corresponding eigenvalues
$\lambda_i\geq 1/\Lambda_{\bB}$. By the cyclicity of
the trace and the symmetry of $\bS$, we have
$$
\tr(\bA\bS\bB\bS)
=\tr(\bS\bA\bS\bB)
=\sum_{i=1}^n\lambda_i
\langle \bA\bS e_i,\bS e_i\rangle \geq \frac{1}{\Lambda_{\bA}\Lambda_{\bB}}
\sum_{i=1}^n\snr{\bS e_i}^2
=\frac{1}{\Lambda_{\bA}\Lambda_{\bB}}\snr{\bS}^2\,.
$$
\end{proof}
\subsection{The canonical flux}\label{sec.canonical} When $\partial a(\cdot)$ is not symmetric, the quantity $\tr((Da(Du))^2)$ does not necessarily control $\snr{Da(Du)}^2$. Following \cite[proof of Proposition 3.2, (3.8)]{DKM}, we shall then couple $a(Du)$ with a second flux, built on the vector field
$$
b_s(z):= (\snr{z}^2+s^2)^{\frac{p-2}{2}}z\,, \qquad z \in \er^n\,,
$$
where $s\geq 0$ is the number appearing in \rif{assa}. Notice that, in the model case \rif{plap}, $a(\cdot)$ and $b_0(\cdot)$ coincide. We have $b_s\in C^{1}(\er^n;\er^n)$, with
\eqn{derbs}
$$
\partial b_s(z)= (\snr{z}^2+s^2)^{\frac{p-2}{2}}\left[\bI+ (p-2)\frac{z\otimes z}{\snr{z}^2+s^2}\right]\qquad \mbox{whenever} \ \snr{z}+s>0
$$
and $\partial b_0(0)=0$. The matrix $\partial b_s(z)$ is therefore symmetric, and it satisfies
\eqn{bell}
$$
\snr{\partial b_s(z)} \leq \Lambda_b(\snr{z}^2+s^2)^{\frac{p-2}{2}}\qquad \mbox{and}\qquad \frac{1}{\Lambda_b}(\snr{z}^2+s^2)^{\frac{p-2}{2}}\snr{\xi}^2 \leq \langle \partial b_s(z)\xi, \xi\rangle
$$
for every $z, \xi \in \er^n$, where
$\Lambda_b:=\sqrt{n}+p-2$. In other words, $b_s(\cdot)$ satisfies \rif{assa}-\rif{azero} with $\Lambda$ replaced by $\Lambda_b$, and Lemma \ref{l.4} applies to it. In particular, using \rif{mon2} both for $b_s(\cdot)$ and for $a(\cdot)$, we find
$$
\snr{b_s(z_1)-b_s(z_2)} \leq \Lambda_b(\snr{z_1}^2+\snr{z_2}^2+s^2)^{\frac{p-2}{2}}\snr{z_1-z_2} \leq \frac{\Lambda_b}{c_0}\snr{a(z_1)-a(z_2)}
$$
for every $z_1, z_2 \in \er^n$. This means that the map
\eqn{defgs}
$$
\mathcal G_s:=b_s\circ a^{-1}\colon \er^n\to \er^n\quad \mbox{is Lipschitz continuous, with} \quad [\mathcal G_s]_{0,1;\er^n}\leq \frac{\Lambda_b}{c_0}\,,
$$
the Lipschitz constant being independent of $s$. Moreover, by Lemma \ref{l.4}, $\mathcal G_s$ is of class $C^1$ in the open set $\mathcal O_s$ defined in \rif{os}, and
\eqn{dergs}
$$
\partial \mathcal G_s(a(z)) = \partial b_s(z)[\partial a(z)]^{-1}\qquad \mbox{whenever} \ \snr{z}+s>0\,.
$$
We shall also use the following two elementary facts. The first is the scaling relation
\eqn{bscal}
$$
t^{2-p}\partial b_s(tz)= \partial b_{s/t}(z)\qquad \mbox{for every} \ t>0 \ \mbox{and}\  z \in \er^n\,,
$$
that follows from \rif{derbs}. The second is that, again by \rif{derbs}, the map $(\sigma, z)\mapsto \partial b_{\sigma}(z)$ is continuous on the compact set 
$$\mathcal C:=\{(\sigma, z)\in [0,\infty)\times \er^n\,
\colon \, 1/2\leq \sqrt{\snr{z}^2+\sigma^2}\leq 2\},$$
 and hence uniformly continuous. Therefore there exists a modulus of continuity $\omega_b(\cdot)$, depending only on $n$ and $p$, such that
\eqn{bcont}
$$
\snr{\partial b_{\sigma_1}(z_1)-\partial b_{\sigma_2}(z_2)} \leq \omega_b(\snr{\sigma_1-\sigma_2}+\snr{z_1-z_2})\qquad \mbox{whenever} \ (\sigma_1,z_1), (\sigma_2,z_2)\in \mathcal C\,.
$$
\subsection{A factorization}\label{sec.fact} The next lemma shows that, although the Hessian of $u$
might not exist, the derivatives of $a(Du)$ and of the
canonical flux $b_s(Du)$ can be simultaneously factorized
through a symmetric matrix field, which formally coincides
with $(\snr{Du}^2+s^2)^{\frac{p-2}{2}}D^2u$\footnote{This identification is formal since the second
derivatives of $u$ need not exist.}. This makes
Lemma \ref{l.8} applicable to solutions of nonhomogeneous
equations.
\begin{lemma}\label{l.9}
Let $u\in W^{1,p}_{\loc}(\Omega)$ be a weak solution to \trif{pde}, under assumptions \trif{assa}-\trif{azero} with $p>2$, and let $\mu \in L^{2}_{\loc}(\Omega)$. Define the matrix fields
$$
(\bA, \bB):=
\begin{cases}
\ \displaystyle \left(\frac{\partial a(Du)}{(\snr{Du}^2+s^2)^{\frac{p-2}{2}}}\,,\ \frac{\partial b_s(Du)}{(\snr{Du}^2+s^2)^{\frac{p-2}{2}}}\right) \quad &\mbox{on} \ \{\snr{Du}+s>0\}\\[10pt]
\ (\bI, \bI) \quad &\mbox{on} \ \{\snr{Du}+s=0\}\,.
\end{cases}
$$
Then $a(Du), b_s(Du)\in W^{1,2}_{\loc}(\Omega;\er^n)$, the matrix $\bB$ is symmetric and both $\bA$ and $\bB$ are elliptic, a.e. in $\Omega$, with constant
\eqn{fixell1}
$$
\Lambda_1:=\max\{\Lambda,\Lambda_b\}\,.
$$
Moreover, there exists a measurable symmetric matrix field $\bS\colon \Omega \to \er^{n\times n}$ such that
\eqn{fact1}
$$
Da(Du)=\bA\bS\,, \qquad Db_s(Du)=\bB\bS\,, \qquad
\snr{\bS}\leq \Lambda\snr{Da(Du)}
$$
hold a.e. in $\Omega$, with $\bS=0$ a.e. on $\{\snr{Du}+s=0\}$.
\end{lemma}

\begin{proof}
The assertions concerning $\bA$ and $\bB$ follow from \rif{assa}, \rif{derbs} and \rif{bell}.
By Proposition \ref{p.1} we have $a(Du)\in W^{1,2}_{\loc}(\Omega;\er^n)$.
Since $b_s(Du)=\mathcal G_s(a(Du))$ and $\mathcal G_s$ is Lipschitz continuous by \rif{defgs}, Lemma \ref{l.2} gives $b_s(Du)\in W^{1,2}_{\loc}(\Omega;\er^n)$.
We set
$$
\Omega_0:=\{x \in \Omega \, \colon \, \snr{Du(x)}+s=0\}\qquad \mbox{and}\qquad \Omega_+:=\Omega\setminus \Omega_0\,.
$$
Since $a(Du)=b_s(Du)=0$ on $\Omega_0$, by locality of gradients, we have
$Da(Du)=Db_s(Du)=0$ a.e. on $\Omega_0$.
Taking $\bS:=0$ on $\Omega_0$, we therefore get \rif{fact1} a.e. on this set.
On $\Omega_+$ we set
$$
\bS:=\bA^{-1}Da(Du)=(\snr{Du}^2+s^2)^{\frac{p-2}{2}}[\partial a(Du)]^{-1}Da(Du)\,.
$$
The first identity in \rif{fact1} follows by definition, while the bound on $\snr{\bS}$ follows from \rif{ellinv}.
Moreover, $a(Du(x))\in\mathcal O_s$ for a.e. $x\in\Omega_+$, so that \rif{chain2} and \rif{dergs} yield
$$
\begin{aligned}
Db_s(Du)&=\partial\mathcal G_s(a(Du))Da(Du)\\
&=\partial b_s(Du)[\partial a(Du)]^{-1}Da(Du)
=\bB\bS \qquad \mbox{a.e. on} \ \Omega_+\,.
\end{aligned}
$$
It remains to prove that $\bS$ is symmetric a.e. on
$\Omega_+$. Let $\mathcal V\Subset\mathcal O_s$ be open
and take $\eta\in C^\infty_0(\mathcal O_s)$ such that
$\eta\equiv 1$ on $\mathcal V$. Setting
$\psi:=\eta(a(Du))$, we have
$$
\psi\in W^{1,2}_{\loc}(\Omega)\,,\qquad
\psi Du=(\eta\,a^{-1})(a(Du))
\in W^{1,2}_{\loc}(\Omega;\er^n)\,,
$$
as $\eta\,a^{-1}$, extended by zero outside $\mathcal O_s$,
is of class $C^1$ with bounded derivatives.
Let $\varphi\in C^\infty_0(\Omega)$ and choose an open set
$\mathcal U\Subset\Omega$ containing $\supp\varphi$.
Since $\psi\varphi\in W^{1,2}_0(\mathcal U)$ and
$Du\in L^2(\mathcal U;\er^n)$, we may test the
distributional identity
$\partial_{x_k}\partial_{x_i}u
=\partial_{x_i}\partial_{x_k}u$
with $\psi\varphi$ by density, for every
$i,k\in\{1,\ldots,n\}$. This gives
$$
\partial_{x_k}(\psi\partial_{x_i}u)
-\partial_{x_i}(\psi\partial_{x_k}u)
=\partial_{x_i}u\,\partial_{x_k}\psi
-\partial_{x_k}u\,\partial_{x_i}\psi
$$
in the sense of distributions and hence a.e. in $\Omega$,
as all terms belong to $L^1_{\loc}(\Omega)$.
On $\{a(Du)\in\mathcal V\}$, by the chain rule and
\rif{os}, we have a.e.
$
D\psi=0$ and 
$D(\psi Du)=[\partial a(Du)]^{-1}Da(Du)$. 
It follows that $\bS$ is symmetric a.e. on this set.
A standard covering argument completes the proof.
\end{proof}
\subsection{The $L^q$-approximation lemma}\label{sec.approx} The central result of this section is the following:
\begin{lemma}\label{p.3}
Let $q \in (2,\infty)$. There exists a constant $c_q\equiv c_q(\datah,q)\geq 1$ such that, for every $\eps \in (0,1)$, there exists a number $\delta\equiv \delta(\datah,q,\eps)\in (0,1)$ with the following property: if $a\in C^{1}(\er^n;\er^n)$ is a vector field satisfying \trif{assa}-\trif{assh} with $p>2$, $u \in W^{1,p}(\B_1)$ is a weak solution to $$-\di a(Du)=\mu$$ in $\B_1$, with $\mu \in L^{2}(\B_1)$, and
\eqn{approx1}
$$
\left(\mint_{\B_1}\snr{a(Du)-a_0}^2\dx\right)^{1/2}\leq 1\qquad \mbox{and}\qquad \left(\mint_{\B_1}\snr{\mu}^2\dx\right)^{1/2}\leq \delta
$$
hold for some $a_0\in \er^n$, then there exists $\bV \in L^{q}(\B_{1/2};\er^{n\times n})$ such that
\eqn{approx2}
$$
\left(\mint_{\B_{1/2}}\snr{\bV}^q\dx\right)^{1/q}\leq c_q\qquad \mbox{and}\qquad \left(\mint_{\B_{1/2}}\snr{Da(Du)-\bV}^2\dx\right)^{1/2}\leq \eps\,.
$$
\end{lemma}
We stress that the constants $c_q$ and $\delta$ are
independent of $a_0$, of the parameter $s\geq 0$ and
of the particular vector field $a(\cdot)$ under
consideration. Moreover, $c_q$ is independent of
$\eps$. 
\begin{proof}[Proof of Lemma \ref{p.3}]
The proof is by contradiction and is divided into five steps and uses some elements from \cite{dm09}. 

{\em Step 1: Contradiction.} We let
\eqn{defcq}
$$
c_q:=\max\{c_{\textnormal{h}}, c_{\textnormal{l}}\}\,,
$$
where $c_{\textnormal{h}}\equiv c_{\textnormal{h}}(\datah,q)$ is the constant appearing in \rif{hom3}, and $c_{\textnormal{l}}\equiv c_{\textnormal{l}}(n,\Lambda)$ is the constant appearing in \rif{lim10} below. Assume that the assertion is false for this choice of $c_q$. Then there exist $\eps \in (0,1)$ and sequences $\{s_j\}\subset [0,\infty)$, $\{a_j\}\subset C^{1}(\er^n;\er^n)$, $\{u_j\}\subset W^{1,p}(\B_1)$, $\{\mu_j\}\subset L^{2}(\B_1)$ and $\{\xi_j\}\subset \er^n$ such that, for every $j \in \en$: the vector field $a_j(\cdot)$ satisfies \rif{assa}-\rif{assh} with $s\equiv s_j$ (and with the fixed $\Lambda,\omega(\cdot), c_{H}$), $u_j$ is a weak solution to $-\di a_j(Du_j)=\mu_j$ in $\B_1$,
\eqn{lim1}
$$
\left(\mint_{\B_1}\snr{a_j(Du_j)-\xi_j}^2\dx\right)^{1/2}\leq 1\qquad \mbox{and}\qquad \left(\mint_{\B_1}\snr{\mu_j}^2\dx\right)^{1/2}\leq \frac 1j\,,
$$
but
\eqn{lim2}
$$
\left(\mint_{\B_{1/2}}\snr{\bV}^q\dx\right)^{1/q}\leq c_q \ \Longrightarrow \ \left(\mint_{\B_{1/2}}\snr{Da_j(Du_j)-\bV}^2\dx\right)^{1/2}> \eps
$$
holds for every $\bV \in L^{q}(\B_{1/2};\er^{n\times n})$. We set
$$
z_j:=a_j^{-1}(\xi_j)\,, \quad
T_j:=\sqrt{\snr{z_j}^2+s_j^2}\,,\quad
G_j:=a_j(Du_j)-a_j(z_j)\,, \quad
H_j:=b_{s_j}(Du_j)-b_{s_j}(z_j)\,,
$$
and we denote by $\bA_j, \bB_j$ and $\bS_j$ the matrix fields provided by Lemma \ref{l.9}, applied to $u_j$ (with $a\equiv a_j$ and $s\equiv s_j$). Therefore $\bS_j$ and $\bB_j$ are symmetric, $\bA_j$ and $\bB_j$ are elliptic with the constant $\Lambda_1$ in \rif{fixell1}, and
\eqn{lim3}
$$
DG_j=\bA_j\bS_j\,, \qquad DH_j=\bB_j\bS_j\,, \qquad \snr{\bS_j}\leq \Lambda\snr{DG_j}
$$
hold a.e. in $\B_1$. In the following, we shall repeatedly pass to subsequences, that will not be relabelled.

{\em Step 2: Compactness.} By \rif{lim1}$_1$, the sequence $\{G_j\}$ is bounded in $L^{2}(\B_1;\er^n)$. By Proposition \ref{p.1}, applied to $u_j$ with
$a_0\equiv \xi_j$, and a standard covering argument,
it follows that $\{G_j\}$ is bounded in
$W^{1,2}(\B_{\tau};\er^n)$ for every $\tau <1$. By \rif{defgs} and \rif{chain1}, the same holds for $\{H_j\}$, as
$$
\snr{H_j}\leq c\snr{G_j}\qquad \mbox{and}\qquad \snr{DH_j}\leq c\snr{DG_j}\,,
$$
with $c\equiv c(n,p,\Lambda)$. Therefore, up to subsequences, there exist $G, H \in W^{1,2}_{\loc}(\B_1;\er^n)$ such that
\eqn{lim5}
$$
\begin{cases}
\ G_j \to G\,, \ \ H_j \to H \quad &\mbox{strongly in} \ L^{2}_{\loc}(\B_1;\er^n) \ \mbox{and a.e. in} \ \B_1\\[3pt]
\ DG_j \rightharpoonup DG\,, \ \ DH_j \rightharpoonup DH \quad &\mbox{weakly in} \ L^{2}_{\loc}(\B_1;\er^{n\times n})\,.
\end{cases}
$$
Moreover, by Fatou's lemma and \rif{lim1}, we have
\eqn{lim6}
$$
\left(\mint_{\B_1}\snr{G}^2\dx\right)^{1/2}\leq 1\qquad \mbox{and}\qquad \di G=0 \ \ \mbox{a.e. in} \ \B_1\,,
$$
the last assertion following from the fact that $\di G_j=-\mu_j\to 0$ in $L^{2}(\B_1)$. Still passing to a subsequence, we can assume that either $\sup_j T_j<\infty$ or $T_j\to \infty$. We shall treat these two cases in Step 3 and Step 4, respectively. In both cases, we are going to prove that
\eqn{lim7}
$$
\left(\mint_{\B_{1/2}}\snr{DG}^q\dx\right)^{1/q}\leq c_q
$$
holds, where $c_q$ is the constant defined in \rif{defcq}, and that there exist measurable matrix fields $\bA, \bB, \bS\colon \B_1\to \er^{n\times n}$, and a measurable set $Z\subset \B_1$, such that $\bS \in L^{2}_{\loc}(\B_1;\er^{n\times n})$ is symmetric and
\eqn{lim8}
$$
\begin{cases}
\ DG=\bA\bS\,, \quad DH=\bB\bS\quad \mbox{a.e. in} \ \B_1\,, \qquad  \bS=0 \quad \mbox{a.e. on} \ Z\\[3pt]
\ \bA_j \to \bA\,, \quad \bB_j\to \bB \quad \mbox{a.e. on} \ \B_1\setminus Z\,.
\end{cases}
$$

{\em Step 3: The case $\sup_j T_j<\infty$.} In this case, up to subsequences, we can assume that $s_j\to s_*$ and $z_j\to z_*$, for some $s_*\geq 0$ and $z_*\in \er^n$. We first show that the vector fields $a_j(\cdot)$ converge, too. By \rif{assa} and \rif{mon3}, the sequences $\{a_j\}$ and $\{\partial a_j\}$ are uniformly bounded on every ball $\overline{\B_M}$, $M\geq 1$. Moreover, the sequence $\{\partial a_j\}$ is equicontinuous on $\overline{\B_M}$. To see this, set $\bar s:=\sup_j s_j$ and, given $\varsigma >0$, choose first $\varrho \in (0,1)$ such that $2\Lambda\varrho^{p-2}\leq \varsigma$, and then $\delta_0>0$ such that $(2M+\bar s)^{p-2}\omega(\delta_0/\varrho)\leq \varsigma$. Take $z_1, z_2 \in \overline{\B_M}$ with $\snr{z_1-z_2}\leq \delta_0$ and set $d_j:=s_j+\snr{z_1}+\snr{z_2}$. If $d_j\leq \varrho$, then \rif{assa}$_1$ gives $\snr{\partial a_j(z_1)-\partial a_j(z_2)}\leq 2\Lambda d_j^{p-2}\leq \varsigma$; if, instead, $d_j>\varrho$, then \rif{assom} gives 
$$\snr{\partial a_j(z_1)-\partial a_j(z_2)}\leq d_j^{p-2}\omega(\snr{z_1-z_2}/d_j)\leq (\bar s+2M)^{p-2}\omega(\delta_0/\varrho)\leq \varsigma.$$
 By the Ascoli-Arzel\`a theorem and a diagonal argument, and recalling that $a_j(0)=0$, we find a vector field $a_*\in C^{1}(\er^n;\er^n)$ such that, up to subsequences,
\eqn{lim9}
$$
a_j \to a_* \quad \mbox{and} \quad \partial a_j \to \partial a_* \qquad \mbox{uniformly on compact subsets of} \ \er^n\,.
$$
Passing to the limit in the inequalities satisfied by $a_j(\cdot)$, and using that $\omega(\cdot)$ is continuous, we see that $a_*(\cdot)$ satisfies \rif{assa}, \rif{azero} and \rif{assom} with $s\equiv s_*$. In particular, Lemma \ref{l.4} and Proposition \ref{p.1}
apply to $a_*(\cdot)$.

Next, we prove the strong convergence of the gradients. Let $x \in \B_1$ be a point such that $G_j(x)\to G(x)$, and set $\bar z:=a_*^{-1}(G(x)+a_*(z_*))$. By \rif{mon5}, applied to $a_j(\cdot)$, and \rif{lim9}, we have
$$
c_0\snr{Du_j(x)-\bar z}^{p-1} \leq \snr{a_j(Du_j(x))-a_j(\bar z)} = \snr{G_j(x)+a_j(z_j)-a_j(\bar z)} \to \snr{G(x)+a_*(z_*)-a_*(\bar z)}=0\,.
$$
Therefore the sequence $\{Du_j\}$ converges a.e. in $\B_1$. On the other hand, again by \rif{mon5} and by \rif{lim1}, the sequence $\{Du_j-z_j\}$ is bounded in $L^{2(p-1)}(\B_1;\er^n)$, and so is $\{Du_j\}$. As $2(p-1)>p$, by Vitali's convergence theorem we conclude that $\{Du_j\}$ converges strongly in $L^{p}(\B_1;\er^n)$. By Poincar\'e's inequality, the functions $u_j-(u_j)_{\B_1}$ then converge in $W^{1,p}(\B_1)$ to a function $h\in W^{1,p}(\B_1)$, and we have
\eqn{lim11}
$$
Du_j \to Dh \quad \mbox{strongly in} \ L^{p}(\B_1;\er^n) \ \mbox{and a.e. in} \ \B_1\,.
$$
By \rif{lim9}, \rif{lim11} and the continuity of $(\sigma,z)\mapsto b_{\sigma}(z)$, we can identify the limits in \rif{lim5} as
\eqn{lim12}
$$
G=a_*(Dh)-a_*(z_*)\qquad \mbox{and}\qquad H=b_{s_*}(Dh)-b_{s_*}(z_*)\,.
$$
In particular, by \rif{lim6}, $h$ is a weak solution to $-\di a_*(Dh)=0$ in $\B_1$.

In order to apply Proposition \ref{p.2}, it suffices to
verify that the particular solution $h$ obtained above
satisfies \rif{hom1}, with $s\equiv s_*$. To this end,
we use \rif{assh} at the level of the approximating
vector fields $a_j(\cdot)$. By \rif{mon3}, \rif{mon5}
and the Browder--Minty theorem, there exists a unique
weak solution $h_j\in u_j+W^{1,p}_0(\B_1)$ to
$-\di a_j(Dh_j)=0$ in $\B_1$. Testing the weak formulations of the equations solved by $u_j$ and $h_j$ with $u_j-h_j$, and using \rif{mon5}, \rif{lim1}$_2$, and Poincar\'e and H\"older's inequalities (recall that $p>2$), we find
$$
c_0\int_{\B_1}\snr{Du_j-Dh_j}^p\dx \leq \int_{\B_1}\mu_j(u_j-h_j)\dx \leq \frac{c}{j}\nr{Du_j-Dh_j}_{L^{p}(\B_1)}\,,
$$
with $c\equiv c(n,p)$, so that $\nr{Du_j-Dh_j}_{L^{p}(\B_1)}\to 0$ and, by \rif{lim11}, $Dh_j\to Dh$ strongly in $L^{p}(\B_1;\er^n)$. Applying \rif{assh}, with $B_R\equiv \B_1$,
to $h_j$ gives
$$
\nr{Dh_j}_{L^{\infty}(\B_{3/4})} +  [Dh_j]_{0,\frac 1{p-1};\B_{3/4}} \leq c_{H}\left(\mint_{\B_1}\snr{Dh_j}^p\dx\right)^{1/p} + c_{H}s_j  \,,
$$
and the right-hand side of this inequality converges to the right-hand side of \rif{hom1} (with $s\equiv s_*$). In particular, the sequence $\{Dh_j\}$ is equibounded and equicontinuous in $\B_{3/4}$, so that, by the Ascoli-Arzel\`a theorem, it converges to $Dh$ uniformly in $\B_{3/4}$, up to subsequences. As both the sup-norm and the H\"older seminorm are lower semicontinuous with respect to pointwise convergence, we conclude that $h$ satisfies \rif{hom1} with $s\equiv s_*$. By \rif{lim12} and \rif{lim6}, assumption \rif{hom2}
is satisfied too, with $a\equiv a_*$ and
$a_0\equiv a_*(z_*)$. Proposition \ref{p.2} then
yields that
$$
\left(\mint_{\B_{1/2}}\snr{DG}^q\dx\right)^{1/q}=\left(\mint_{\B_{1/2}}\snr{Da_*(Dh)}^q\dx\right)^{1/q}\leq c_{\textnormal{h}}\leq c_q\,,
$$
that is \rif{lim7}. As for \rif{lim8}, we apply Lemma \ref{l.9} to $h$ (with $a\equiv a_*$, $s\equiv s_*$ and $\mu \equiv 0$), and denote by $\bA, \bB$ and $\bS$ the matrix fields obtained in this way; moreover, we set $Z:=\{x \in \B_1\, \colon \, s_*+\snr{Dh(x)}=0\}$. By \rif{lim12} and Lemma \ref{l.9}, the first line of \rif{lim8} holds, and $\bS \in L^{2}_{\loc}(\B_1;\er^{n\times n})$ by \rif{fact1}. Finally, for a.e. $x \in \B_1\setminus Z$, by \rif{lim11} we have $s_j+\snr{Du_j(x)}\to s_*+\snr{Dh(x)}>0$ and therefore, using \rif{lim9} and the continuity of $(\sigma,z)\mapsto \partial b_{\sigma}(z)$ at the points where $\sigma+\snr{z}>0$, we get
$$
\bA_j(x)= \frac{\partial a_j(Du_j(x))}{(\snr{Du_j(x)}^2+s_j^2)^{\frac{p-2}{2}}} \to \frac{\partial a_*(Dh(x))}{(\snr{Dh(x)}^2+s_*^2)^{\frac{p-2}{2}}}=\bA(x)
$$
and, similarly, $\bB_j(x)\to \bB(x)$. This completes the proof of \rif{lim7}-\rif{lim8} in the case $\sup_j T_j<\infty$.

{\em Step 4: The case $T_j\to \infty$.} In this case the limiting problem is linear. Discarding finitely many indices, we can assume that $T_j>0$ for every $j$. By \rif{assa} and \rif{bell}, the matrices
$$
\bA_j^0:= T_j^{2-p}\partial a_j(z_j)\qquad \mbox{and}\qquad \bB_j^0:= T_j^{2-p}\partial b_{s_j}(z_j)
$$
are elliptic with the constant in \rif{fixell1}, and $\bB_j^0$ is symmetric. Therefore, up to subsequences, we have $\bA_j^0\to \bA$ and $\bB_j^0\to \bB$, where $\bA, \bB \in \er^{n\times n}$ are constant matrices, which are still elliptic with the constant in \rif{fixell1}; moreover, $\bB$ is symmetric and $\bA$ satisfies \rif{ellmat} with $\Lambda_0\equiv \Lambda$. We set
$$
Y_j:=T_j^{p-2}(Du_j-z_j)\,,
$$
and observe that the lower bound in \rif{mon2}, applied to $a_j(\cdot)$, gives 
$$\snr{G_j}\geq c_0(\snr{Du_j}^2+\snr{z_j}^2+s_j^2)^{\frac{p-2}{2}}\snr{Du_j-z_j},$$
 and therefore
\eqn{lim13}
$$
\snr{Y_j}\leq \frac{\snr{G_j}}{c_0}\qquad \mbox{a.e. in} \ \B_1\,.
$$
Let $x \in \B_1$ be a point such that $G_j(x)\to G(x)$. By \rif{lim13}, we have
\eqn{lim14}
$$
\frac{\snr{Du_j(x)-z_j}}{T_j} = \frac{\snr{Y_j(x)}}{T_j^{p-1}} \leq  \frac{\snr{G_j(x)}}{c_0T_j^{p-1}} \to 0\,,
$$
and therefore there exists $j_x \in \en$ such that $\snr{Du_j(x)-z_j}\leq T_j/4$ for every $j\geq j_x$. For such indices we set
$z_{j,\lambda}:=z_j+\lambda(Du_j(x)-z_j)$
for $\lambda\in[0,1]$. The reverse triangle inequality
in $\er^{n+1}$ gives
$$
\frac{3}{4}\leq
\frac{\sqrt{\snr{z_{j,\lambda}}^2+s_j^2}}{T_j}
\leq \frac{5}{4}\,,
$$
that is, all the points $z_{j,\lambda}/T_j$ belong to
the set $\{z \in \er^n\, \colon \,
1/2\leq \sqrt{\snr{z}^2+(s_j/T_j)^2}\leq 2\}$. Recalling \rif{scalass}, we can therefore use \rif{anncont} for the vector field $z \mapsto T_j^{1-p}a_j(T_jz)$, and \rif{bscal}-\rif{bcont} for $b_{s_j}(\cdot)$, thereby obtaining
\eqn{lim16}
$$
\begin{cases}
\ \snr{T_j^{2-p}\partial a_j(z_{j,\lambda})-\bA_j^0} \leq \omega_0\left(\snr{Du_j(x)-z_j}/T_j\right)\\[4pt]
\ \snr{T_j^{2-p}\partial b_{s_j}(z_{j,\lambda})-\bB_j^0} \leq \omega_b\left(\snr{Du_j(x)-z_j}/T_j\right)
\end{cases}
$$
for every $\lambda \in [0,1]$ and $j\geq j_x$. Writing
$$
G_j(x)= \bA_j^1(x)Y_j(x)\,, \qquad \mbox{where} \ \ \bA_j^1(x):= \int_0^1T_j^{2-p}\partial a_j(z_{j,\lambda})\dla\,,
$$
and, similarly, 
$$H_j(x)=\bB_j^1(x)Y_j(x)\,, \qquad \mbox{where}\ \ \bB_j^1(x):=\int_0^1T_j^{2-p}\partial b_{s_j}(z_{j,\lambda})\dla,$$
from \rif{lim14} and \rif{lim16} we infer that
$\bA_j^1(x)\to \bA$ and $\bB_j^1(x)\to \bB$.
As $\bA$ is invertible, so is $\bA_j^1(x)$ for all
sufficiently large $j$. We deduce that 
$Y_j(x)=[\bA_j^1(x)]^{-1}G_j(x)\to \bA^{-1}G(x)$
and $H_j(x)\to \bB\bA^{-1}G(x)$. Finally, using
\rif{lim16} with $\lambda=1$, and observing that
$\sqrt{\snr{Du_j(x)}^2+s_j^2}/T_j\to 1$
by \rif{lim14}, we also have
$$
\bA_j(x)=
\left(\frac{T_j^2}{\snr{Du_j(x)}^2+s_j^2}\right)^{\frac{p-2}{2}}
T_j^{2-p}\partial a_j(Du_j(x))\to \bA
$$
and, similarly, $\bB_j(x)\to \bB$. Summarizing, and recalling \rif{lim5}, we have proved that
\eqn{lim17}
$$
Y_j \to \bA^{-1}G\,, \qquad H=\bB\bA^{-1}G\,, \qquad \bA_j \to \bA\,, \qquad \bB_j \to \bB
$$
hold a.e. in $\B_1$. We now observe that $Y_j=Dw_j$, where
$$
w_j(x):= T_j^{p-2}\left[u_j(x)-\langle z_j,x\rangle\right]-T_j^{p-2}\left(u_j-\langle z_j,\cdot \rangle\right)_{\B_1}\,.
$$
By \rif{lim13}, \rif{lim1} and Poincar\'e's inequality,
the sequence $\{w_j\}$ is bounded in $W^{1,2}(\B_1)$
and therefore, up to a subsequence, converges weakly
in $W^{1,2}(\B_1)$ to a function $w$. Since $\{Dw_j\}$
is bounded in $L^2(\B_1;\er^n)$ and
$Dw_j=Y_j\to\bA^{-1}G$ a.e. by \rif{lim17}, we infer
that $Dw=\bA^{-1}G$, so that
\eqn{lim18}
$$
G=\bA Dw\qquad \mbox{and}\qquad H=\bB Dw\,.
$$
In turn, by \rif{lim6} we have $\di(\bA Dw)=0$ in $\B_1$. As $\bA$ is a constant matrix, its skew-symmetric part does not contribute to the equation, and $w$ is therefore a weak solution to the linear, constant-coefficient elliptic equation $\di(\bA_{\sym}Dw)=0$. In particular, $w$ is smooth in $\B_1$, and the standard interior estimates for such equations, together with \rif{lim18}, \rif{ellinv} and \rif{lim6}, give
\eqn{lim10}
$$
\nr{DG}_{L^{\infty}(\B_{1/2})} \leq \Lambda\nr{D^2w}_{L^{\infty}(\B_{1/2})} \leq c\left(\mint_{\B_1}\snr{Dw}^2\dx\right)^{1/2}\leq c\Lambda\left(\mint_{\B_1}\snr{G}^2\dx\right)^{1/2}\leq c_{\textnormal{l}}\,,
$$
where $c_{\textnormal{l}}\equiv c_{\textnormal{l}}(n,\Lambda)$. By \rif{defcq}, this implies \rif{lim7}. Moreover, \rif{lim17} and \rif{lim18} give that \rif{lim8} holds with the choices $\bS:=D^2w$ and $Z:=\emptyset$.

{\em Step 5: Strong convergence and conclusion.}
We now proceed with the proof in both cases
considered in Steps 3 and 4. We set
$$
X_j:=G_j-G\qquad \mbox{and}\qquad \tilde X_j:=H_j-H\,.
$$
By \rif{lim3} and \rif{lim8}, we can write
\eqn{lim19}
$$
DX_j=\bA_j(\bS_j-\bS)+\bE_j\qquad \mbox{and}\qquad D\tilde X_j=\bB_j(\bS_j-\bS)+\tilde \bE_j\,,
$$
where $\bE_j:=(\bA_j-\bA)\bS$ and $\tilde \bE_j:=(\bB_j-\bB)\bS$. By \rif{lim8} we have that $\bE_j \to 0$ and $\tilde \bE_j \to 0$ a.e. in $\B_1$; indeed, $\bS=0$ on $Z$, while $\bA_j \to \bA$ and $\bB_j \to \bB$ on $\B_1\setminus Z$. As $\snr{\bE_j}+\snr{\tilde \bE_j}\leq c\snr{\bS}$ and $\bS \in L^{2}_{\loc}(\B_1;\er^{n\times n})$, Lebesgue's dominated convergence theorem gives
\eqn{lim20}
$$
\bE_j \to 0\quad \mbox{and} \quad \tilde \bE_j \to 0\qquad \mbox{strongly in} \ L^{2}_{\loc}(\B_1;\er^{n\times n})\,.
$$
Moreover, by \rif{lim3} and Step 2, the sequence $\{\bS_j-\bS\}$ is bounded in $L^{2}_{\loc}(\B_1;\er^{n\times n})$. We now fix a cut-off function $\phi \in C^{\infty}_{0}(\B_1)$ such that $0\leq \phi \leq 1$ and $\phi \equiv 1$ on $\B_{1/2}$, and apply Lemma \ref{l.7} with $X\equiv X_j$ and $Y\equiv \tilde X_j$. This gives
\eqn{lim21}
$$
\int_{\B_1} \phi\,  \tr(DX_j\, D\tilde X_j)\dx= \int_{\B_1} \phi\, \di X_j\, \di \tilde X_j \dx - \int_{\B_1} \langle (D\tilde X_j)X_j- (\di \tilde X_j)X_j, D\phi\rangle \dx\,.
$$
By \rif{lim5} and \rif{lim6}, we have that $X_j \to 0$ strongly in $L^{2}_{\loc}(\B_1;\er^n)$ and that $\di X_j=-\mu_j \to 0$ strongly in $L^{2}(\B_1)$, while $\{D\tilde X_j\}$ is bounded in $L^{2}_{\loc}(\B_1;\er^{n\times n})$. Therefore the right-hand side of \rif{lim21} tends to zero as $j \to \infty$. As for the left-hand side, we use \rif{lim19} to write
$$
 \tr(DX_j\, D\tilde X_j) = \tr\left(\bA_j(\bS_j-\bS)\bB_j(\bS_j-\bS)\right) + \tr\left(\bA_j(\bS_j-\bS)\tilde \bE_j\right)+ \tr\left(\bE_j D\tilde X_j\right)\,.
$$
The matrices $\bS_j-\bS$ and $\bB_j$ are symmetric.
Moreover, by \rif{derbs} and the definition of $\bB_j$,
we have $\bB_j\geq\bI$. Lemma \ref{l.8} therefore
applies with $\Lambda_{\bA}=\Lambda$ and
$\Lambda_{\bB}=1$, giving
$$
\tr(\bA_j(\bS_j-\bS)\bB_j(\bS_j-\bS))
\geq \frac{1}{\Lambda}\snr{\bS_j-\bS}^2\,.
$$
This is the point where the choice of the canonical
flux is essential. Here and in the following, when considering pointwise values of Sobolev maps and of their derivatives, we refer to the values of their precise representatives, which are defined almost everywhere.

On the other hand, by \rif{lim20} the last two terms in the expansion of $\tr(DX_j\, D\tilde X_j)$ converge to zero in $L^{1}_{\loc}(\B_1)$, being products of a sequence that is bounded in $L^{2}_{\loc}$ and of one that converges to zero in $L^{2}_{\loc}$. All in all, from \rif{lim21} we conclude that
$$
\frac{1}{\Lambda} \limsup_{j\to\infty}
\int_{\B_{1/2}}\snr{\bS_j-\bS}^2\dx
\leq \lim_{j\to\infty} \int_{\B_1}
\phi\,\tr(DX_j\, D\tilde X_j)\dx =0\,.
$$
Recalling \rif{lim19}$_1$ and \rif{lim20}, this implies that $DG_j \to DG$ strongly in $L^{2}(\B_{1/2};\er^{n\times n})$. Since $Da_j(Du_j)=DG_j$, taking $\bV:=DG$ and recalling \rif{lim7}, we find a contradiction to \rif{lim2} for $j$ large enough. The proof is complete.
\end{proof}
\subsection{Proof of Theorem \ref{t.2}}\label{sec.proofsoa}

\begin{proof}
In the following we set $a(z)=|z|^{p-2}z$. The proof is a modification of the one for Lemma \ref{p.3} and therefore we confine ourselves to reporting the modifications. 
We first consider the case $B_{\varrho}\equiv\B_1$ and
$\lambda=1$; at the very end we explain how to obtain the general case. We take $c_q$ as in \rif{defcq}, recalling that
in the model case all the quantities in $\datah$ depend only
on $n$ and $p$. Fix $\eps\in(0,1)$. 

We first prove (ii) for some $K_{\eps}\geq 1$ and
$\delta_1\in(0,1)$. By rotational invariance we may assume
that $a_0=\snr{a_0}e_1$, where $e_1$ is the first coordinate
vector. Indeed, under the change $u(x)\mapsto u(Qx)$, with
$Q$ orthogonal, $a_0$ and $\bV(x)$ are replaced by $Q^Ta_0$
and $Q^T\bV(Qx)Q$, respectively. Arguing by contradiction as in Step~1 of the proof of
Lemma \ref{p.3}, we could otherwise find sequences
satisfying \rif{lim1} with $a_j\equiv a$, $s_j=0$,
$\xi_j=\snr{\xi_j}e_1$ and $\snr{\xi_j}>j$, such that
\rif{lim2} holds for every map $\bV$ of the form in (ii)
with $e=e_1$. In the notation of that proof we have
$$
T_j=\snr{\xi_j}^{1/(p-1)}\to\infty\,,\qquad
z_j=T_je_1\,,\qquad
\bA_j^0=T_j^{2-p}\partial a(z_j)
=\partial a(e_1)=:\bA\,.
$$
Steps~2, 4 and 5 of the same proof then give, up to a subsequence,
$$
Da(Du_j)\to DG=\bA D^2w
\qquad\mbox{strongly in }L^2(\B_{1/2};\er^{n\times n})\,,
$$
where $w\in W^{1,2}(\B_1)$ is $\bA$-harmonic in $\B_1$.
In view of \rif{lim7}, taking $\bV=DG$ contradicts
\rif{lim2} for $j$ sufficiently large.

With $K_{\eps}$ now fixed, we prove (i) for some
$\delta_2\in(0,1)$. Arguing again by contradiction, this time
we have $\snr{\xi_j}\leq K_{\eps}$ and therefore
$T_j\leq K_{\eps}^{1/(p-1)}$. Step~3 now replaces Step~4
and, by \rif{lim12} and Step~5, we obtain
$$
Da(Du_j)\to DG=Da(Dh)
\qquad\mbox{strongly in }L^2(\B_{1/2};\er^{n\times n})\,,
$$
where $h\in W^{1,p}(\B_1)$ is $p$-harmonic in $\B_1$.
Again, \rif{lim7} yields the desired contradiction.
Taking $\delta:=\min\{\delta_1,\delta_2\}$ completes the proof
of (i). 

Finally, let $B_{\varrho}\equiv B_{\varrho}(x_0)$ and
$\lambda>0$. We apply \rif{scal3}--\rif{scal5} with
$t^{p-1}=\varrho\lambda$. Recalling that $a_t\equiv a$,
for $x=x_0+\varrho y$ we have
$$
\tilde u(y)=\frac{u(x)}{\varrho t}\,,\qquad
\tilde\mu(y)=\frac{\mu(x)}{\lambda}\,,\qquad
a(D\tilde u(y))=\frac{a(Du(x))}{\varrho\lambda}\,,\qquad
Da(D\tilde u)(y)=\frac{Da(Du)(x)}{\lambda}\,.
$$
Thus, \rif{soa1} reduces to \rif{approx1} with
$\tilde a_0:=a_0/(\varrho\lambda)$ in place of $a_0$.
We can therefore apply to $\tilde u$ the result just proved
for the unit ball and $\lambda=1$. Denoting by $\tilde\bV$
the resulting comparison field and setting
$
\bV(x):=\lambda\tilde\bV(y),
$
a change of variables gives \rif{soa2}.

Now, if $\snr{a_0}\leq K_{\eps}\varrho\lambda$, then
$\snr{\tilde a_0}\leq K_{\eps}$ and therefore, by (i),
$\tilde\bV=Da(D\tilde h)$ for some $p$-harmonic function
$\tilde h$ in $\B_1$. Taking $h(x):=\varrho t\,\tilde h(y)$,
we see that $h$ is $p$-harmonic in $B_{\varrho}$ and that
$\bV=Da(Dh)$ in $B_{\varrho/2}$.

If, instead, $\snr{a_0}>K_{\eps}\varrho\lambda$, then
$\snr{\tilde a_0}>K_{\eps}$ and, by (ii),
$\tilde\bV=\bA D^2\tilde w$ for some $\bA$-harmonic
function $\tilde w$ in $\B_1$. Notice that the matrix
$\bA$ is unchanged, as
$\tilde a_0/\snr{\tilde a_0}=a_0/\snr{a_0}$.
Taking $w(x):=\varrho^2\lambda\,\tilde w(y)$, we conclude
that $w$ is $\bA$-harmonic in $B_{\varrho}$ and that
$\bV=\bA D^2w$ in $B_{\varrho/2}$.
This completes the proof.
\end{proof}

\section{Proof of Theorem \ref{t.1}}\label{sec.proof}

\subsection{An estimate on a single ball}\label{sec.ball}
Throughout this section we work under the assumptions
of Theorem \ref{t.1}. We start by deriving a level set
estimate on a single ball, as a consequence of
Lemma \ref{p.3} and a suitable scaling argument.
\begin{lemma}\label{l.10}
Let $q\in(2,\infty)$. There exists $c_1\equiv c_1(\datah,q)\geq1$ such that
whenever $K\geq2$ and $\eta\in(0,1)$ satisfy
$$
\frac{ c_1 }{K^{q-2}}\leq\eta,
$$
we can choose $M\equiv M(\datah,q,\eta)>1$ sufficiently large for the
following assertion to hold. If $B\Subset\Omega$ is a ball and
$\lambda>0$ satisfies
\eqn{ball1}
$$
 \left(\mint_B \snr{Da(Du)}^2\dx\right)^{1/2}\leq\lambda,\qquad
 \left(\mint_B\snr{\mu}^2\dx\right)^{1/2}\leq\frac{\lambda}{M},
$$
then
\eqn{ball2}
$$
 \int_{\{x\in B/2\colon \snr{Da(Du)(x)}>K\lambda\}} \snr{Da(Du)}^2\dx
 \leq\eta\,\lambda^2\snr{B/2}.
$$
\end{lemma}

\begin{proof}
In the following we shall use the shortened notation $B=B_r(x_0)$. Using Poincar\'e's inequality and \rif{ball1} we find 
$$
 \left(\mint_B\snr{a(Du)-(a(Du))_B}^2\dx\right)^{1/2}
 \leq c_{*} r\left(\mint_B \snr{Da(Du)}^2\dx\right)^{1/2}
 \leq c_{*} r\lambda,
$$
where $c_{*}\equiv c_{*}(n)\geq1$. Next, with $c_q$ having been defined in Lemma~\ref{p.3}, we take
$$
 c_1:=8 c_{*}^2(2c_{*})^{q-2}c_q^q,\qquad
 \eps:=\frac{\sqrt{\eta}}{2\sqrt{2}\,c_{*}}.
$$
Finally, let $\delta\equiv\delta(\datah,q,\eps)\in(0,1)$ be the
smallness parameter provided by Lemma \ref{p.3} for the
above choice of $\eps$, and set
$$
M:=\frac{1}{\delta}>1\,.
$$
Notice that, since $\eps$ depends only on $n$ and $\eta$,
we have $M\equiv M(\datah,q,\eta)$. In particular, $M$
is independent of $K$. This choice ensures that the
smallness assumption on the datum in \rif{approx1} is
satisfied after the rescaling described below.

To proceed, we rescale as in \rif{scal3}--\rif{scal5} with the choice $t^{p-1}=c_{*} r\lambda$, 
so that we have 
$$-\di a_t(D\tilde u)=\tilde\mu$$ in $\B_1$, and the vector field $a_t(\cdot)$
satisfies the same assumptions by \rif{scalass}, with $s_t=s/t$.
For $y\in \B_1$ this gives
$$
 a_t(D\tilde u(y))=\frac{a(Du(x_0+ry))}{c_{*}r\lambda},\qquad
 \tilde\mu(y)=\frac{\mu(x_0+ry)}{c_{*}\lambda},
$$
and
$$
 Da_t(D\tilde u)(y)=\frac{Da(Du)(x_0+ry)}{c_{*}\lambda}.
$$
By \rif{ball1},
$$
 \left(\mint_{\B_1}\snr{\tilde\mu}^2\dy\right)^{1/2}
 =\frac{1}{c_{*}\lambda}\left(\mint_B\snr{\mu}^2\dx\right)^{1/2}
 \leq\frac{1}{c_{*}M}\leq\frac{1}{M}.
$$
Together with the oscillation estimate above, this gives
\rif{approx1} with $a_0=(a(Du))_B/(c_{*}r\lambda)$.
Let $\bV$ be the comparison field provided by Lemma~\ref{p.3}
for $a_t(\cdot)$ and $\tilde u$. By the triangle inequality,
at almost every point of $\B_{1/2}$ we have either
$$
\snr{Da_t(D\tilde u)}\leq 2\snr{Da_t(D\tilde u)-\bV}
\qquad \mbox{or}\qquad
\snr{Da_t(D\tilde u)}\leq 2\snr{\bV}\,.
$$
In the second case, whenever $\snr{Da_t(D\tilde u)}>K/c_{*}$,
we necessarily have $\snr{\bV}>K/(2c_{*})$.
 Changing variables and
using \rif{approx2}, we therefore obtain
$$
\begin{aligned}
 &\frac{1}{\snr{B/2}}
 \int_{\{x\in B/2\colon\snr{Da(Du)(x)}>K\lambda\}}
       \snr{Da(Du)}^2\dx\\
 &\quad\leq 4 c_{*}^2\lambda^2
 \left[\mint_{\B_{1/2}}\snr{Da_t(D\tilde u)-\bV}^2\dy
 +\left(\frac{2c_{*}}{K}\right)^{q-2}
 \mint_{\B_{1/2}}\snr{\bV}^q\dy\right]\\
 &\quad\leq 4 c_{*}^2\lambda^2
 \left[\eps^2+\left(\frac{2c_{*}}{K}\right)^{q-2}c_q^q\right]
 =\frac{\lambda^2}{2}\big(\eta+c_1 K^{2-q}\big).
\end{aligned}
$$
Since $c_1 K^{2-q}\leq\eta$, this proves \rif{ball2}.
\end{proof}

\subsection{The exit time argument}\label{sec.exit}
In this section we complete the proof of Theorem \ref{t.1}. The information that Lemma \ref{l.10} provides on single balls is transferred to the level sets of $Da(Du)$ via an exit time argument, that we implement in the form used in \cite[Section~4, Step~2, (39)--(44)]{AM}; see also \cite{min7} for the choice of the levels and specific use of iteration lemmas. The idea is the following. For every sufficiently large number $\lambda$, almost every point at which $\snr{Da(Du)}$ exceeds a large multiple of $\lambda$ is the centre of a ball on which the average of the composite quantity $\snr{Da(Du)}^2+M^2\snr{\mu}^2$ equals exactly $\lambda^2$, while the same average stays below $\lambda^2$ on the larger concentric balls. Here $M$ is the large constant coming from Lemma \ref{l.10}. A countable family of such balls, once enlarged, covers the level set under consideration. Lemma \ref{l.10} applies on the enlarged balls, while the exit time condition allows us to control the measure of each ball of the covering via the integrals of $\snr{Da(Du)}^2$ and $\snr{\mu}^2$ over suitable level sets. The outcome is the level-set inequality of Lemma \ref{l.11} below. This is finally integrated with respect to $\lambda$ in Section \ref{sec.proofth}, where the proof of Theorem \ref{t.1} is concluded.

\subsection{Setting}\label{sec.setting}
In the rest of the section $u$, $\mu$ and $\gamma$ are as in the statement of Theorem \ref{t.1}, that is, $u\in W^{1,p}_{\loc}(\Omega)$ is a weak solution to \rif{pde}, under assumptions \rif{assa}-\rif{assh} with $p>2$, and $\mu \in L^{\gamma}_{\loc}(\Omega)$ for some $\gamma \in (2,\infty)$. As $\gamma>2$, we have $\mu \in L^{2}_{\loc}(\Omega)$ and Proposition \ref{p.1} gives $a(Du)\in W^{1,2}_{\loc}(\Omega;\er^n)$, so that
\eqn{lev0}
$$
\snr{Da(Du)}^2+\snr{\mu}^2\in L^{1}_{\loc}(\Omega)\,.
$$
This is all the integrability information on $Da(Du)$ that is available at this stage. We fix a ball $B_{2R}\equiv B_{2R}(x_0)\Subset \Omega$. From now on, all the balls denoted by $B_{\tau}$, without any indication of the centre, are centred at $x_0$, while balls with a different centre will always be denoted in full, as in $B_r(x)$. For $\lambda \geq 0$ and $0<\tau \leq 3R/2$, we consider the upper level sets
$$
 E(\lambda,\tau):=\left\{x\in B_\tau\, \colon \, \snr{Da(Du)(x)}>\lambda\right\}\,.
$$
We next introduce the parameters of the proof. Lemma \ref{l.10} will be used with the choice $q\equiv 2\gamma$. Accordingly, from now on $c_1\equiv c_1(\datah,\gamma)\geq 1$ denotes the constant appearing in Lemma \ref{l.10} for this choice of $q$, while $K\geq 2$ and $\eta \in (0,1)$ are two numbers such that
\eqn{lev1}
$$
c_1K^{2-2\gamma}\leq \eta\,.
$$
Finally, $M\equiv M(\datah,\gamma,\eta)>1$ is the number that Lemma \ref{l.10} associates to such a choice of $q$ and $\eta$. The values of $K$ and $\eta$ will be fixed only in \rif{int4} below, as functions of $\datah$ and $\gamma$; this will eventually make $M$ depend only on $\datah$ and $\gamma$, too. Until then, $K$ and $\eta$ are arbitrary numbers satisfying \rif{lev1}, and the only property of $K,\eta$ and $M$ we are going to use is that Lemma \ref{l.10} applies with them. We finally introduce the levels. We fix radii
$$
R\leq \tau_1<\tau_2\leq \frac{3R}{2}
$$
and, for every ball $B\subset B_{3R/2}$, not necessarily centred at $x_0$, we set
\eqn{lev2}
$$
\Psi(B):=\mint_{B}\left(\snr{Da(Du)}^2+M^2\snr{\mu}^2\right)\dx\,.
$$
This quantity is finite by \rif{lev0}. We then define
\eqn{lev3}
$$
 \lambda_0:=\left(\frac{15R}{\tau_2-\tau_1}\right)^{n/2}\sqrt{\Psi(B_{3R/2})}\,.
$$
The exit time argument will be performed at levels $\lambda>\lambda_0$. Notice that $\lambda_0$ depends on the radii $\tau_1$ and $\tau_2$, and that it may blow up when $\tau_2-\tau_1\to 0$; this dependence will be dealt with in Step 4 of Section \ref{sec.proofth}, by means of an iteration lemma.

\subsection{A level-set inequality}\label{sec.level}
The outcome of the exit time argument is the following:
\begin{lemma}\label{l.11}
With the notation of Section \ref{sec.setting}, let $K\geq 2$ and $\eta \in (0,1)$ be such that \trif{lev1} holds, let $M$ be the corresponding number provided by Lemma \ref{l.10}, and let $\lambda_0$ be the number defined in \trif{lev3}, where $R\leq \tau_1<\tau_2\leq 3R/2$. Then the inequality
\eqn{lev11}
$$
\begin{aligned}
 \int_{E(K\lambda,\tau_1)}\snr{Da(Du)}^2\dx
 &\leq 2\cdot5^n\eta
 \int_{E(\lambda/2,\tau_2)}\snr{Da(Du)}^2\dx\\
 &\quad +2\cdot5^n\eta M^2
 \int_{B_{\tau_2}\cap \{\snr{\mu}>\lambda/(2M)\}}\snr{\mu}^2\dx
\end{aligned}
$$
holds for every $\lambda>\lambda_0$.
\end{lemma}
\begin{proof}
We fix $\lambda>\lambda_0$ for the rest of the proof,
which we divide into four steps.

{\em Step 1: Exit time balls.} We start by observing that, whenever $x\in B_{\tau_1}$ and $(\tau_2-\tau_1)/10\leq r\leq \tau_2-\tau_1$, we have
\eqn{lev4}
$$
B_r(x)\subset B_{\tau_2}\subset B_{3R/2}\qquad \mbox{and}\qquad \Psi(B_r(x))<\lambda^2\,.
$$
Indeed, the inclusions follow from $\snr{x-x_0}+r<\tau_1+(\tau_2-\tau_1)=\tau_2\leq 3R/2$. As for the inequality, enlarging the domain of integration and recalling the definitions in \rif{lev2} and \rif{lev3}, we have
$$
\begin{aligned}
\Psi(B_r(x)) & \leq \frac{\snr{B_{3R/2}}}{\snr{B_r(x)}}\, \Psi(B_{3R/2})=\left(\frac{3R}{2r}\right)^n\Psi(B_{3R/2})\\
& \leq \left(\frac{15R}{\tau_2-\tau_1}\right)^n\Psi(B_{3R/2})=\lambda_0^2<\lambda^2\,.
\end{aligned}
$$
This explains the choice made in \rif{lev3}: the averages of $\snr{Da(Du)}^2+M^2\snr{\mu}^2$ stay below the level $\lambda^2$ on all the balls which are centred in $B_{\tau_1}$ and whose radius is comparable to $\tau_2-\tau_1$. We now look at small radii. By \rif{lev0} and Lebesgue's differentiation theorem, there exists a negligible set $\mathcal N\subset B_{3R/2}$, independent of $\lambda$, such that
\eqn{lev6}
$$
\lim_{r\to 0}\, \Psi(B_r(x))=\snr{Da(Du)(x)}^2+M^2\snr{\mu(x)}^2
$$
holds for every $x\in B_{3R/2}\setminus \mathcal N$. Let us take a point $x\in E(K\lambda,\tau_1)\setminus \mathcal N$; if no such point exists, then $E(K\lambda,\tau_1)$ is negligible and \rif{lev11} is trivial. As $K\geq 2$, by \rif{lev6} and the very definition of $E(K\lambda,\tau_1)$ we have
$$
\lim_{r\to 0}\, \Psi(B_r(x))\geq \snr{Da(Du)(x)}^2>K^2\lambda^2\geq 4\lambda^2\,.
$$
Therefore the averages $\Psi(B_r(x))$ are larger than $\lambda^2$ when $r$ is small enough, while they are smaller than $\lambda^2$ when $r\geq (\tau_2-\tau_1)/10$, by \rif{lev4}. On the other hand, by the absolute continuity of the integral, the function $r\mapsto \Psi(B_r(x))$ is continuous on $(0,\tau_2-\tau_1]$. It follows that the set of those radii $r\in (0,\tau_2-\tau_1]$ such that $\Psi(B_r(x))=\lambda^2$ is non-empty and compact, and that it is contained in $(0,(\tau_2-\tau_1)/10)$. We can therefore define the exit time radius
$$
r_x:=\max\left\{r\in (0,\tau_2-\tau_1]\, \colon \, \Psi(B_r(x))=\lambda^2\right\}\,,
$$
that is, $r_x$ is the largest radius at which the averages of $\snr{Da(Du)}^2+M^2\snr{\mu}^2$ over the balls centred at $x$ touch the level $\lambda^2$. Using again the continuity of $r\mapsto \Psi(B_r(x))$ and \rif{lev4}, the maximality of $r_x$ implies that
\eqn{lev7}
$$
\begin{cases}
\ \displaystyle 0<r_x<\frac{\tau_2-\tau_1}{10}\\[9pt]
\ \Psi(B_{r_x}(x))=\lambda^2\\[5pt]
\ \Psi(B_r(x))<\lambda^2 \quad \mbox{for every} \ r\in (r_x,\tau_2-\tau_1]\,.
\end{cases}
$$

{\em Step 2: Covering.} We consider the family of balls $\{B_{r_x}(x)\}$, where $x$ varies in $E(K\lambda,\tau_1)\setminus \mathcal N$. By \rif{lev7}$_1$ the radii of such balls do not exceed $(\tau_2-\tau_1)/10$. As in Step 2 of the proof of Proposition \ref{p.2}, we can therefore use Vitali's covering lemma to extract an at most countable subfamily $\{B_i\}$ of mutually disjoint balls, with $B_i\equiv B_{r_i}(x_i)$, $x_i\in E(K\lambda,\tau_1)\setminus \mathcal N$ and $r_i\equiv r_{x_i}$, such that
\eqn{lev8}
$$
E(K\lambda,\tau_1)\setminus \mathcal N\subset \bigcup_{i}5B_i\,.
$$
As $x_i\in B_{\tau_1}$ and $10r_i<\tau_2-\tau_1$ by \rif{lev7}$_1$, we have
\eqn{lev9}
$$
B_i\subset 5B_i\subset 10B_i\subset B_{\tau_2}\subset B_{3R/2}\Subset \Omega\,.
$$
Moreover, we use \rif{lev7} with $x\equiv x_i$, taking $r\equiv 10r_i\in (r_i,\tau_2-\tau_1)$ in \rif{lev7}$_3$; recalling the definition in \rif{lev2}, this yields
\eqn{lev5}
$$
\begin{cases}
\ \displaystyle \mint_{B_i}\left(\snr{Da(Du)}^2+M^2\snr{\mu}^2\right)\dx=\lambda^2\\[11pt]
\ \displaystyle \mint_{10B_i}\left(\snr{Da(Du)}^2+M^2\snr{\mu}^2\right)\dx<\lambda^2\,.
\end{cases}
$$
These are the two properties of the exit time balls we are going to use. The inequality in \rif{lev5}$_2$ makes Lemma \ref{l.10} applicable on $10B_i$, while the identity in \rif{lev5}$_1$ allows us to bound the measure of $B_i$.

{\em Step 3: Estimates on the balls $B_i$.} We fix a ball $B_i$ from the family determined in Step 2. By \rif{lev5}$_2$ we have
$$
\left(\mint_{10B_i}\snr{Da(Du)}^2\dx\right)^{1/2}<\lambda\qquad \mbox{and}\qquad \left(\mint_{10B_i}\snr{\mu}^2\dx\right)^{1/2}<\frac{\lambda}{M}\,,
$$
that is, both the conditions in \rif{ball1} are satisfied on the ball $B\equiv 10B_i$, which is such that $10B_i\Subset \Omega$ by \rif{lev9}. Recalling \rif{lev1} and the choice $q\equiv 2\gamma$, we can apply Lemma \ref{l.10} on $10B_i$, and \rif{ball2} reads as
\eqn{lev10}
$$
\int_{5B_i\cap \{\snr{Da(Du)}>K\lambda\}}\snr{Da(Du)}^2\dx\leq \eta\lambda^2\snr{5B_i}=5^n\eta\lambda^2\snr{B_i}\,.
$$
We now bound $\lambda^2\snr{B_i}$. For this, we write \rif{lev5}$_1$ in the form
$$
\lambda^2\snr{B_i}=\int_{B_i}\snr{Da(Du)}^2\dx+M^2\int_{B_i}\snr{\mu}^2\dx
$$
and we split the two integrals on the right-hand side according to the size of the integrands. Specifically, in the first integral we distinguish between the points where $\snr{Da(Du)}\leq \lambda/2$ and those where $\snr{Da(Du)}>\lambda/2$, and in the second one between the points where $\snr{\mu}\leq \lambda/(2M)$ and those where $\snr{\mu}>\lambda/(2M)$. As $\snr{Da(Du)}^2\leq \lambda^2/4$ and $M^2\snr{\mu}^2\leq \lambda^2/4$ hold in the former cases, respectively, we find
$$
\begin{aligned}
\int_{B_i}\snr{Da(Du)}^2\dx & \leq \frac{\lambda^2}{4}\snr{B_i}+\int_{B_i\cap \{\snr{Da(Du)}> \lambda/2\}}\snr{Da(Du)}^2\dx\\
M^2\int_{B_i}\snr{\mu}^2\dx & \leq \frac{\lambda^2}{4}\snr{B_i}+M^2\int_{B_i\cap \{\snr{\mu}> \lambda/(2M)\}}\snr{\mu}^2\dx\,.
\end{aligned}
$$
Using the last two inequalities in the previous identity, and reabsorbing the terms $\lambda^2\snr{B_i}/4$ on the left-hand side, we obtain
\eqn{lev12}
$$
\lambda^2\snr{B_i}\leq 2\int_{B_i\cap E(\lambda/2,\tau_2)}\snr{Da(Du)}^2\dx+2M^2\int_{B_i\cap \{\snr{\mu}>\lambda/(2M)\}}\snr{\mu}^2\dx\,.
$$
Here we have also used that $B_i\cap \{\snr{Da(Du)}>\lambda/2\}=B_i\cap E(\lambda/2,\tau_2)$, which is a consequence of $B_i\subset B_{\tau_2}$; see \rif{lev9}.

{\em Step 4: Summation.} By \rif{lev8} and $\snr{\mathcal N}=0$, the enlarged balls $5B_i$ cover $E(K\lambda,\tau_1)$ up to a negligible set. Therefore, using first \rif{lev10} and then \rif{lev12}, we find
$$
\begin{aligned}
\int_{E(K\lambda,\tau_1)}\snr{Da(Du)}^2\dx & \ \leq \ \sum_{i}\int_{5B_i\cap \{\snr{Da(Du)}>K\lambda\}}\snr{Da(Du)}^2\dx\\
& \stackleq{lev10} 5^n\eta\sum_{i}\lambda^2\snr{B_i}\\
& \stackleq{lev12} 2\cdot 5^n\eta\sum_{i}\int_{B_i\cap E(\lambda/2,\tau_2)}\snr{Da(Du)}^2\dx\\
& \qquad \quad +2\cdot 5^n\eta M^2\sum_{i}\int_{B_i\cap \{\snr{\mu}>\lambda/(2M)\}}\snr{\mu}^2\dx\,.
\end{aligned}
$$
As the balls $B_i$ are mutually disjoint and contained in $B_{\tau_2}$ by \rif{lev9}, the two sums appearing in the last two lines are bounded by the two integrals appearing on the right-hand side of \rif{lev11}, respectively. This proves \rif{lev11} and the proof is complete.
\end{proof}

\subsection{Integration and conclusion}\label{sec.proofth}
We now integrate the level-set inequality \rif{lev11} with respect to $\lambda$, and then we choose the parameters $K$ and $\eta$. The crucial point is that the whole right-hand side of \rif{lev11} is multiplied by $\eta$, and that, by \rif{lev1}, this number can be taken as small as we please provided $K$ is large enough. This will allow us to reabsorb, by iteration, the term involving the truncated integral $\mathcal I_N(\tau_2)$ defined below. We keep the notation introduced in Section \ref{sec.setting}; in particular, in Steps 1 and 2 below $K$ and $\eta$ are still arbitrary numbers satisfying \rif{lev1}, and $R\leq \tau_1<\tau_2\leq 3R/2$ are arbitrary radii. We proceed in five steps.

{\em Step 1: Truncation and a layer-cake formula.} For $N>0$ and $R\leq \tau\leq 3R/2$, we set
\eqn{int1}
$$
 \mathcal I_N(\tau):=\int_{B_\tau}\snr{Da(Du)}^2
       \min\left\{\snr{Da(Du)},N\right\}^{\gamma-2}\dx\,.
$$
The truncation at level $N$ is needed since, at this stage, we do not know yet that $Da(Du)$ belongs to $L^{\gamma}$. The quantities in \rif{int1} are instead always finite, and can therefore be reabsorbed. Indeed, by \rif{lev0} we have
\eqn{int2}
$$
\sup_{R\leq \tau\leq 3R/2}\, \mathcal I_N(\tau)\leq N^{\gamma-2}\int_{B_{3R/2}}\snr{Da(Du)}^2\dx<\infty
$$
for every $N>0$. We shall use the following elementary fact: if $f,g\colon B_{\tau}\to [0,\infty)$ are measurable functions and $b>0$, then
\eqn{layer}
$$
(\gamma-2)\int_0^N\lambda^{\gamma-3}\int_{B_{\tau}\cap \{g>b\lambda\}}f\dx\dla=\int_{B_\tau}f\min\left\{\frac{g}{b},N\right\}^{\gamma-2}\dx\,.
$$
Indeed, as $\gamma>2$, for every $t\geq 0$ we have
$$
 (\gamma-2)\int_0^N\lambda^{\gamma-3}\ind_{\{t>b\lambda\}}\dla=(\gamma-2)\int_0^{\min\{t/b,N\}}\lambda^{\gamma-3}\dla
 =\min\left\{\frac{t}{b},N\right\}^{\gamma-2}\,,
$$
and \rif{layer} follows by taking $t\equiv g(x)$, multiplying by $f(x)$, integrating over $B_{\tau}$, and finally using Tonelli's theorem to exchange the order of integration on the left-hand side.

{\em Step 2: Integration of the level-set inequality.} We consider the quantity
$$
\mbox{(I)}:=(\gamma-2)\int_0^N\lambda^{\gamma-3}\int_{E(K\lambda,\tau_1)}\snr{Da(Du)}^2\dx\dla\,,
$$
that we are going to estimate both from below and from above. As for the estimate from below, we use \rif{layer} with the choices $\tau\equiv \tau_1$, $f\equiv \snr{Da(Du)}^2$, $g\equiv \snr{Da(Du)}$ and $b\equiv K$, thereby obtaining
$$
\mbox{(I)}=\int_{B_{\tau_1}}\snr{Da(Du)}^2\min\left\{\frac{\snr{Da(Du)}}{K},N\right\}^{\gamma-2}\dx\geq K^{2-\gamma}\, \mathcal I_N(\tau_1)\,.
$$
Here we have used that $\min\{t/K,N\}\geq \min\{t,N\}/K$ holds for every $t\geq 0$, as $K\geq 1$. As for the estimate from above, the level-set inequality \rif{lev11} is available only when $\lambda>\lambda_0$. Therefore, setting $N_0:=\min\{\lambda_0,N\}$, we split $\mbox{(I)}=\mbox{(II)}+\mbox{(III)}$, where $\mbox{(II)}$ and $\mbox{(III)}$ are defined as $\mbox{(I)}$, but with the integration with respect to $\lambda$ being performed over $(0,N_0)$ and over $(N_0,N)$, respectively. In order to estimate $\mbox{(II)}$ we simply use that $E(K\lambda,\tau_1)\subset B_{3R/2}$ and that $N_0\leq \lambda_0$, so that
$$
\mbox{(II)}\leq (\gamma-2)\int_0^{\lambda_0}\lambda^{\gamma-3}\dla\int_{B_{3R/2}}\snr{Da(Du)}^2\dx=\lambda_0^{\gamma-2}\int_{B_{3R/2}}\snr{Da(Du)}^2\dx\,.
$$
As for $\mbox{(III)}$, this term vanishes when $\lambda_0\geq N$. Otherwise, we have $N_0=\lambda_0$ and \rif{lev11} can be used for every $\lambda \in (\lambda_0,N)$; after doing this, we enlarge the domain of integration with respect to $\lambda$ to the whole interval $(0,N)$. In any case, we have
$$
\begin{aligned}
\mbox{(III)}&\leq 2\cdot 5^n\eta\, (\gamma-2)\int_0^N\lambda^{\gamma-3}\int_{E(\lambda/2,\tau_2)}\snr{Da(Du)}^2\dx\dla\\
&\quad +2\cdot 5^n\eta\, M^2(\gamma-2)\int_0^N\lambda^{\gamma-3}\int_{B_{\tau_2}\cap \{\snr{\mu}>\lambda/(2M)\}}\snr{\mu}^2\dx\dla\\
&=:2\cdot 5^n\eta\left[\mbox{(IV)}+\mbox{(V)}\right]\,.
\end{aligned}
$$
The last two terms are again evaluated via \rif{layer}. For $\mbox{(IV)}$ we take $\tau\equiv \tau_2$, $f\equiv \snr{Da(Du)}^2$, $g\equiv \snr{Da(Du)}$ and $b\equiv 1/2$; recall that $E(\lambda/2,\tau_2)=B_{\tau_2}\cap \{\snr{Da(Du)}>\lambda/2\}$. Using also that $\min\{2t,N\}\leq 2\min\{t,N\}$ holds for every $t\geq 0$, we obtain
$$
\mbox{(IV)}=\int_{B_{\tau_2}}\snr{Da(Du)}^2\min\left\{2\snr{Da(Du)},N\right\}^{\gamma-2}\dx\leq 2^{\gamma-2}\, \mathcal I_N(\tau_2)\,.
$$
For $\mbox{(V)}$ we instead take $\tau\equiv \tau_2$, $f\equiv \snr{\mu}^2$, $g\equiv \snr{\mu}$ and $b\equiv 1/(2M)$, and this time we simply discard the truncation, thereby getting
$$
\mbox{(V)}=M^2\int_{B_{\tau_2}}\snr{\mu}^2\min\left\{2M\snr{\mu},N\right\}^{\gamma-2}\dx\leq 2^{\gamma-2}M^{\gamma}\int_{B_{3R/2}}\snr{\mu}^{\gamma}\dx\,.
$$
This is the point where the assumption $\mu \in L^{\gamma}_{\loc}(\Omega)$ comes into play. Merging the estimates found for the terms $\mbox{(I)}$-$\mbox{(V)}$ we arrive at
$$
K^{2-\gamma}\, \mathcal I_N(\tau_1)\leq \lambda_0^{\gamma-2}\int_{B_{3R/2}}\snr{Da(Du)}^2\dx+2\cdot 5^n\eta\, 2^{\gamma-2}\left(\mathcal I_N(\tau_2)+M^{\gamma}\int_{B_{3R/2}}\snr{\mu}^{\gamma}\dx\right)
$$
and, multiplying both sides by $K^{\gamma-2}$, we conclude with
\eqn{int5}
$$
 \mathcal I_N(\tau_1)
 \leq (K\lambda_0)^{\gamma-2}\int_{B_{3R/2}}\snr{Da(Du)}^2\dx +2\cdot5^n\eta(2K)^{\gamma-2}
 \left(\mathcal I_N(\tau_2)+M^\gamma
 \int_{B_{3R/2}}\snr{\mu}^\gamma\dx\right)\,.
$$
This last inequality holds whenever $R\leq \tau_1<\tau_2\leq 3R/2$ and $N>0$, and for every choice of $K$ and $\eta$ as in \rif{lev1}.

{\em Step 3: Choice of the parameters.} We now choose $K$ -- increasing the constant that determines the separation between levels --
and $\eta$ in such a way that the constant multiplying $\mathcal I_N(\tau_2)$ on the right-hand side of \rif{int5} equals $1/2$, and that \rif{lev1} is satisfied. To this end, we take
\eqn{int4}
$$
K:=2\left(5^nc_1\right)^{1/\gamma}\qquad \mbox{and}\qquad \eta:=\frac{1}{4\cdot 5^n(2K)^{\gamma-2}}\,.
$$
As $c_1\geq 1$, we have $K\geq 2$ and $\eta \in (0,1)$. Moreover, since our choice implies $K^{\gamma}=2^{\gamma}5^nc_1$, it follows that
$$
c_1K^{2-2\gamma}=\frac{c_1}{K^{\gamma}}\cdot \frac{1}{K^{\gamma-2}}=\frac{1}{2^{\gamma}5^nK^{\gamma-2}}=\frac{1}{4\cdot 5^n(2K)^{\gamma-2}}=\eta\,,
$$
so that \rif{lev1} holds and the choice in \rif{int4} is admissible. Notice that no vicious circle arises here, as the constant $c_1$ in Lemma \ref{l.10} is independent of $K$ and $\eta$. This is also the point where it is essential to use Lemma \ref{l.10} with an exponent $q$ which is larger than $\gamma$: the integration performed in Step 2 produces the factor $K^{\gamma-2}$ in \rif{int5}, and this must be compensated by the decay $K^{2-q}$ provided by Lemma \ref{l.10}, which is possible since $K^{\gamma-q}\to 0$ as $K\to \infty$. Any choice $q>\gamma$ would work, and $q=2\gamma$ is just a convenient one. As $c_1\equiv c_1(\datah,\gamma)$, by \rif{int4} both $K$ and $\eta$ depend only on $\datah$ and $\gamma$, and therefore the same happens for the number $M$ determined via Lemma \ref{l.10}. Summarizing, $K$, $\eta$ and $M$ depend only on $\datah$ and $\gamma$; in particular, they are independent of the radii $\tau_1,\tau_2$ and of the truncation level $N$. With the choice in \rif{int4} we have $2\cdot5^n\eta(2K)^{\gamma-2}=1/2$, and \rif{int5} becomes
\eqn{int7}
$$
\mathcal I_N(\tau_1)\leq \frac 12\, \mathcal I_N(\tau_2)+(K\lambda_0)^{\gamma-2}\int_{B_{3R/2}}\snr{Da(Du)}^2\dx+\frac{M^{\gamma}}{2}\int_{B_{3R/2}}\snr{\mu}^{\gamma}\dx\,.
$$

{\em Step 4: Iteration.} In the following, $c$ denotes a constant depending only on $\datah$ and $\gamma$. We start by making the dependence of the right-hand side of \rif{int7} on $\tau_2-\tau_1$ explicit. Recalling the definitions in \rif{lev2} and \rif{lev3}, we have
$$
\lambda_0^{\gamma-2}\int_{B_{3R/2}}\snr{Da(Du)}^2\dx\leq \left(\frac{15R}{\tau_2-\tau_1}\right)^{n(\gamma-2)/2}\snr{B_{3R/2}}\Psi(B_{3R/2})^{\gamma/2}\,.
$$
In turn, by the convexity of $t\mapsto t^{\gamma/2}$ and H\"older's inequality (recall that $\gamma>2$), it follows that
$$
\begin{aligned}
\Psi(B_{3R/2})^{\gamma/2}&\leq 2^{\gamma/2-1}\left(\mint_{B_{3R/2}}\snr{Da(Du)}^2\dx\right)^{\gamma/2}+2^{\gamma/2-1}M^{\gamma}\left(\mint_{B_{3R/2}}\snr{\mu}^2\dx\right)^{\gamma/2}\\
&\leq 2^{\gamma/2-1}\left(\mint_{B_{3R/2}}\snr{Da(Du)}^2\dx\right)^{\gamma/2}+2^{\gamma/2-1}M^{\gamma}\mint_{B_{3R/2}}\snr{\mu}^{\gamma}\dx\,.
\end{aligned}
$$
Finally, as $\tau_2-\tau_1\leq R/2$, we have $R/(\tau_2-\tau_1)\geq 2$, and therefore the last term in \rif{int7} can be estimated as
$$
\frac{M^{\gamma}}{2}\int_{B_{3R/2}}\snr{\mu}^{\gamma}\dx\leq \left(\frac{R}{\tau_2-\tau_1}\right)^{n(\gamma-2)/2}\snr{B_{3R/2}}\, M^{\gamma}\mint_{B_{3R/2}}\snr{\mu}^{\gamma}\dx\,.
$$
Using the content of the last three displays in \rif{int7}, and recalling that $K\equiv K(\datah,\gamma)$ and that $\snr{B_{3R/2}}=(3/2)^n\snr{B_R}$, we arrive at
\eqn{int8}
$$
\begin{aligned}
 \mathcal I_N(\tau_1)
 &\leq \frac 12\, \mathcal I_N(\tau_2)\\
 &\quad +c\left(\frac{R}{\tau_2-\tau_1}\right)^{n(\gamma-2)/2}
 \snr{B_R}
 \left[\left(\mint_{B_{3R/2}}\snr{Da(Du)}^2\dx\right)^{\gamma/2}
 +M^\gamma\mint_{B_{3R/2}}\snr{\mu}^\gamma\dx\right]\,.
\end{aligned}
$$
The constant $c$ appearing in \rif{int8} is independent of $\tau_1,\tau_2$ and $N$, and therefore \rif{int8} holds whenever $R\leq \tau_1<\tau_2\leq 3R/2$ and $N>0$. %

We are now in a position to apply the following classical iteration lemma, for which we refer for instance to \cite[Lemma 6.1]{Gi}: if $\mathcal Z\colon [\varrho_1,\varrho_2]\to [0,\infty)$ is a bounded function such that the inequality
$$
\mathcal Z(\tau_1)\leq \frac 12\, \mathcal Z(\tau_2)+\frac{\mathcal A_0}{(\tau_2-\tau_1)^{\beta_0}}+\mathcal B_0
$$
holds whenever $\varrho_1\leq \tau_1<\tau_2\leq \varrho_2$, where $\mathcal A_0,\mathcal B_0\geq 0$ and $\beta_0>0$ are fixed numbers, then
$$
\mathcal Z(\varrho_1)\leq c\left[\frac{\mathcal A_0}{(\varrho_2-\varrho_1)^{\beta_0}}+\mathcal B_0\right]
$$
holds with $c\equiv c(\beta_0)$. By \rif{int2} and \rif{int8}, the assumptions of this lemma are satisfied with the choices $\mathcal Z\equiv \mathcal I_N$, $[\varrho_1,\varrho_2]\equiv [R,3R/2]$, $\beta_0\equiv n(\gamma-2)/2$ and $\mathcal B_0\equiv 0$, and with $\mathcal A_0$ being equal to $cR^{\beta_0}\snr{B_R}$ times the quantity in square brackets appearing on the right-hand side of \rif{int8}. As $\varrho_2-\varrho_1=R/2$, we obtain
\eqn{int9}
$$
 \mathcal I_N(R)\leq c\snr{B_R}
 \left(\mint_{B_{3R/2}}\snr{Da(Du)}^2\dx\right)^{\gamma/2}
 +cM^\gamma\int_{B_{3R/2}}\snr{\mu}^\gamma\dx\,,
$$
where $c\equiv c(\datah,\gamma)$ is independent of $N$. The right-hand side of \rif{int9} is finite by \rif{lev0} and $\mu \in L^{\gamma}_{\loc}(\Omega)$. Recalling the definition in \rif{int1}, we can therefore let $N\to \infty$ in \rif{int9}; by monotone convergence we get that $Da(Du)\in L^{\gamma}(B_R;\er^{n\times n})$, and that the integral of $\snr{Da(Du)}^{\gamma}$ over $B_R$ is controlled by the right-hand side of \rif{int9}. Dividing by $\snr{B_R}$, taking the $\gamma$-th root and recalling that $M\equiv M(\datah,\gamma)$, we arrive at the reverse H\"older type inequality
\eqn{int6}
$$
 \left(\mint_{B_R}\snr{Da(Du)}^\gamma\dx\right)^{1/\gamma}
 \leq c\left(\mint_{B_{3R/2}}\snr{Da(Du)}^2\dx\right)^{1/2}
 +c\left(\mint_{B_{3R/2}}\snr{\mu}^\gamma\dx\right)^{1/\gamma}\,,
$$
which holds with $c\equiv c(\datah,\gamma)$.

{\em Step 5: Proof of \trif{mainest}.} It remains to estimate the first term on the right-hand side of \rif{int6}, and this is done via Proposition \ref{p.1}. Let $a_0\in \er^n$ be an arbitrary vector. We cover $B_{3R/2}$ with a finite family of balls $\{B_{R/8}(y_k)\}_{k\leq m}$ such that $y_k\in B_{3R/2}$ and $m\equiv m(n)$; notice that $B_{R/4}(y_k)\subset B_{7R/4}\Subset B_{2R}$. We apply \rif{quadest} on the concentric balls $B_{R/8}(y_k)\Subset B_{R/4}(y_k)$, with the same vector $a_0$ for every $k$, and then we enlarge the domains of integration, using that $\snr{B_{2R}}=8^n\snr{B_{R/4}(y_k)}$. This gives
$$
\begin{aligned}
\left(\mint_{B_{R/8}(y_k)}\snr{Da(Du)}^2\dx\right)^{1/2}& \stackleq{quadest} \frac{c}{R}\mint_{B_{R/4}(y_k)}\snr{a(Du)-a_0}\dx+c\left(\mint_{B_{R/4}(y_k)}\snr{\mu}^2\dx\right)^{1/2}\\
& \ \leq \ \frac{c}{R}\mint_{B_{2R}}\snr{a(Du)-a_0}\dx+c\left(\mint_{B_{2R}}\snr{\mu}^2\dx\right)^{1/2}
\end{aligned}
$$
for every $k\leq m$, where $c\equiv c(\data)$. As the balls $B_{R/8}(y_k)$ cover $B_{3R/2}$, and their measure does not exceed the one of $B_{3R/2}$, the average of $\snr{Da(Du)}^2$ over $B_{3R/2}$ is bounded by the sum of the averages of the same function over the balls $B_{R/8}(y_k)$. Using the inequality in the last display for every $k\leq m$, recalling that $m\equiv m(n)$, and finally using H\"older's inequality to estimate the integral involving $\mu$, we get
\eqn{int10}
$$
\begin{aligned}
\left(\mint_{B_{3R/2}}\snr{Da(Du)}^2\dx\right)^{1/2}&\leq \left(\sum_{k=1}^{m}\mint_{B_{R/8}(y_k)}\snr{Da(Du)}^2\dx\right)^{1/2}\\
&\leq \frac{c}{R}\mint_{B_{2R}}\snr{a(Du)-a_0}\dx+c\left(\mint_{B_{2R}}\snr{\mu}^{\gamma}\dx\right)^{1/\gamma}\,,
\end{aligned}
$$
again with $c\equiv c(\data)$. Finally, we use \rif{int10} in \rif{int6}, and we once more enlarge the domain of integration in the last term of \rif{int6}, passing from $B_{3R/2}$ to $B_{2R}$. This yields \rif{mainest} with $c\equiv c(\datah,\gamma)$. As the ball $B_{2R}\Subset \Omega$ and the vector $a_0\in \er^n$ considered here are arbitrary, estimate \rif{mainest} is proved in the generality required by Theorem \ref{t.1}. Finally, since $a(Du)\in L^1_{\loc}(\Omega;\er^n)$,
estimate \rif{mainest} implies that
$Da(Du)\in L^{\gamma}_{\loc}(\Omega;\er^{n\times n})$.
A standard use of 
Poincar\'e's inequality then gives
$a(Du)\in W^{1,\gamma}_{\loc}(\Omega;\er^n)$,
and the proof of Theorem \ref{t.1} is complete.\qed

\section{A BMO estimate}\label{sec.lim}
In this section we establish an endpoint analogue of
Theorem \ref{c.1}. For this, let us recall that the implication
$$
\Delta u\in L^\infty_{\loc}(\Omega)
\Longrightarrow D^2u\in L^\infty_{\loc}(\Omega;\er^{n\times n})
$$
fails in general, see for instance the example in
\cite[Problem~4.9(a)]{GT}, but becomes valid if the space
$L^\infty_{\loc}$ on the right-hand side is replaced by
the slightly larger space $\mathrm{BMO}_{\loc}$, see
\cite[Theorem~10.13, (10.54)]{Gi}. We recall that a map $w\in L^1_{\loc}(\Omega;\er^k)$
belongs to $\mathrm{BMO}(\Omega;\er^k)$ if
$$
[w]_{\mathrm{BMO}(\Omega)}
:=\sup_{B\Subset\Omega}
\mint_B\snr{w-(w)_B}\dx<\infty\,,
$$
where the supremum is taken over all balls $B\Subset\Omega$.
Accordingly, $w\in\mathrm{BMO}_{\loc}(\Omega;\er^k)$
if $[w]_{\mathrm{BMO}(B)}<\infty$ for every ball
$B\Subset\Omega$.
 
\begin{theorem}[The BMO estimate]\label{t.bmo}
Let $p>2$ and set $a(z):=\snr{z}^{p-2}z$. Let
$u\in W^{1,p}_{\loc}(\Omega)$ be a weak solution to \trif{plap}
with $\mu\in L^\infty_{\loc}(\Omega)$. Then
$Da(Du)\in\mathrm{BMO}_{\loc}(\Omega;\er^{n\times n})$ and
$$
[Da(Du)]_{\mathrm{BMO}(B_R)}
\leq \frac{c}{R}\mint_{B_{2R}}\snr{a(Du)-a_0}\dx
+c\nr{\mu}_{L^\infty(B_{2R})}
$$
holds for every ball $B_{2R}\Subset\Omega$ and every $a_0\in\er^n$,
where $c\equiv c(n,p)$.
\end{theorem}

\begin{proof}
{\em Step 1. Scaling and preliminary estimates.}
Fix $B_{2R}\equiv B_{2R}(x_0)\Subset\Omega$ and $a_0\in\er^n$, and set
$$
\lambda:=\frac{1}{R}\mint_{B_{2R}}\snr{a(Du)-a_0}\dx
+\nr{\mu}_{L^\infty(B_{2R})}\,.
$$
We may assume that $\lambda>0$, as otherwise $a(Du)=a_0$
a.e. in $B_{2R}$ and the assertion is trivial.
Taking $\tau^{p-1}=R\lambda$, the scaling procedure described
in \rif{scal3}--\rif{scal5} allows us to reduce matters to
proving that
\eqn{provina}
$$
[Da(Du)]_{\mathrm{BMO}(\B_1)}\leq c\equiv c(n,p)
$$
under the assumption
\eqn{bmodata}
$$
\mint_{\B_2}\snr{a(Du)-a_0}\dx
+\nr{\mu}_{L^\infty(\B_2)}\leq 1\,.
$$
By \rif{quadest}, \rif{bmodata} and a standard covering
argument, we have $\nr{Da(Du)}_{L^2(\B_{3/2})}\leq c$.
Using \rif{bmodata} again and applying Poincar\'e's inequality,
we obtain
\eqn{bmoquad}
$$
\nr{Da(Du)}_{L^2(\B_{3/2})}
+\nr{a(Du)-a_0}_{L^2(\B_{3/2})}\leq c\,.
$$
Since $p'=p/(p-1)<2$, it follows that
$$
\int_{\B_{3/2}}\snr{Du-a^{-1}(a_0)}^p\dx
\stackleq{holdinv} c\int_{\B_{3/2}}\snr{a(Du)-a_0}^{p/(p-1)}\dx
\stackleq{bmoquad} c\,.
$$
Fix now $x\in\B_1$. Since
$B_{1/2}(x)\subset\B_{3/2}$, we find
$$
\left(\mint_{B_{1/2}(x)}\snr{Du-(Du)_{B_{1/2}(x)}}^p\dy\right)^{1/p}
\leq 2\left(\mint_{B_{1/2}(x)}\snr{Du-a^{-1}(a_0)}^p\dy\right)^{1/p}
\leq c\,.
$$
Applying \cite[Theorem~1, (1.3)]{BDFDKMN} on the concentric balls
$B_{1/4}(x)\Subset B_{1/2}(x)$ and recalling \rif{bmodata}, we conclude
that
\eqn{bmoholder}
$$
[Du]_{0,\alpha;B_{1/4}(x)}\leq c_H\,,\qquad
\mbox{where}\quad \alpha:=\frac{1}{p-1}\quad\mbox{and}\quad
c_H\equiv c_H(n,p)\,.
$$

{\em Step 2. Choice of the radius.}
We want to estimate the mean oscillation of $Da(Du)$ over every
ball $B_r(x)\Subset\B_1$, uniformly with respect to $x$ and $r$.
To this end, set
\eqn{definiti}
$$
\varrho_x:=\kappa\min\{1,\snr{Du(x)}^{p-1}\}, \qquad c_H\kappa^\alpha\leq 1/2 \,,
$$
where $\kappa\equiv\kappa(n,p)\in(0,1/8)$ is chosen so that
the above inequality holds.

{\em Step 3. Larger radii $ r\geq\varrho_x/2$.} We claim that
\eqn{bmolarge}
$$
\left(\mint_{B_{r}(x)}\snr{Da(Du)}^2\dy\right)^{1/2}\leq c(n,p)
\qquad\mbox{whenever}\quad r\geq\varrho_x/2
\quad\mbox{and}\quad B_{r}(x)\subset\B_{3/2}\,.
$$
Indeed, if $r\geq\kappa/2$, this follows from \rif{bmoquad}, as
$\kappa$ depends only on $n$ and $p$. If instead
$\varrho_x/2\leq r<\kappa/2$, we necessarily have $\snr{Du(x)}<1$ and
$\snr{Du(x)}^{p-1}=\varrho_x/\kappa\leq 2r/\kappa$. Since $2r<1/4$,
we can use \rif{bmoholder} again to infer that
$$
\sup_{B_{2r}(x)}\snr{a(Du)}
\leq \big(\snr{Du(x)}+c_H(2r)^\alpha\big)^{p-1}
\leq c(\snr{Du(x)}^{p-1}+r)\leq cr\,,
$$
where we have used that $\alpha(p-1)=1$.
Applying \rif{quadest}, this time with the zero vector in place of
$a_0$, we find
$$
\left(\mint_{B_{r}(x)}\snr{Da(Du)}^2\dy\right)^{1/2}
\leq \frac{c}{r}\mint_{B_{2r}(x)}\snr{a(Du)}\dy
+c\nr{\mu}_{L^\infty(B_{2r}(x))}\leq c\,.
$$
This proves \rif{bmolarge} and settles the case $\snr{Du(x)}=0$,
as then $\varrho_x=0$.

{\em Step 4. Small radii $0<r<\varrho_x/2$.}
We shall again take some inspiration from \cite{km13}.
The argument here should be compared with the one in the proof
of Proposition \ref{p.2}. Since $0<r<\varrho_x/2$, we have
$\snr{Du(x)}>0$ by \rif{definiti}. Moreover,
\rif{bmoholder} and \rif{definiti} give
$$
\sup_{B_{\varrho_x}(x)}\snr{Du-Du(x)}
\leq c_H\varrho_x^\alpha\leq c_H\kappa^\alpha \snr{Du(x)}\leq \frac{\snr{Du(x)}}{2}\,.
$$
Thus $\snr{Du}$ is comparable to $\snr{Du(x)}$ throughout $B_{\varrho_x}(x)$ in the sense that 
\eqn{compara}
$$0< \frac{\snr{Du(x)}}{2}\leq\snr{Du}\leq 2\snr{Du(x)} \qquad \mbox{in $B_{\varrho_x}(x)$}.$$
This allows us to linearize the equation in $B_{\varrho_x}(x)$.
Indeed, since $a(Du)\in W^{1,2}(B_{\varrho_x}(x);\er^n)$,
a standard difference quotient argument based on \rif{compara}
gives $u\in W^{2,2}(B_{\varrho_x}(x))$.
Differentiating \rif{plap} in the sense of distributions, we obtain
\eqn{differa}
$$
-\di\big(\partial a(Du)D(D_i u)\big)=D_i\mu
\qquad\mbox{in } B_{\varrho_x}(x)\,,\qquad i\in\{1,\ldots,n\}\,.
$$
For $y\in\B_1$ we set
$$
\bM(y):=\snr{Du(x)}^{2-p}\partial a(Du(x+\varrho_x y))\,,\qquad
v_i(y):=\frac{\snr{Du(x)}^{p-2}}{\varrho_x}D_i u(x+\varrho_x y)\,.
$$
By homogeneity, $\bM(y)=\partial a(Du(x+\varrho_x y)/\snr{Du(x)})$.
By \rif{compara}, the argument of $\partial a(\cdot)$ belongs to the annulus
$\{z\in\er^n\,\colon\,1/2\leq\snr{z}\leq 2\}$, on which
$\partial a(\cdot)$ is uniformly elliptic, bounded and Lipschitz
continuous. Therefore, by \rif{bmoholder}, we obtain
$$
[\bM]_{0,\alpha;\B_1}
\leq c\frac{\varrho_x^\alpha}{\snr{Du(x)}}[Du]_{0,\alpha;B_{\varrho_x}(x)}
\leq c\,,
$$
as $\varrho_x^\alpha\leq\kappa^\alpha \snr{Du(x)}$ by \rif{definiti}. 
We next observe that $Dv_i(y)=\snr{Du(x)}^{p-2}D(D_i u)(x+\varrho_x y)$, so that
\eqn{bmocol}
$$
\bM(y)Dv_i(y)
=\partial a(Du(x+\varrho_x y))D(D_i u)(x+\varrho_x y)
=D_ia(Du)(x+\varrho_x y)\,.
$$
Changing variables in the differentiated equation \rif{differa}, we obtain
$$
-\di_y(\bM Dv_i)=D_{y_i}[\mu(x+\varrho_x y)]
=\di_y(\mu(x+\varrho_x y)e_i)\qquad\mbox{in }\B_1\,,
$$
where $e_i$ denotes the $i$-th coordinate vector. By ellipticity,
\rif{bmocol} and \rif{bmolarge} with $r=\varrho_x$, we have
$$
\left(\mint_{\B_1}\snr{Dv_i}^2\dy\right)^{1/2}
\leq c\left(\mint_{B_{\varrho_x}(x)}\snr{Da(Du)}^2\dy\right)^{1/2}
\leq c\,.
$$
We are now in a position to apply Lemma \ref{l.bmolinear} below
with $g(y):=\mu(x+\varrho_x y)e_i$. Recalling \rif{bmodata},
we obtain
\eqn{bmolinear}
$$
[Dv_i]_{\mathrm{BMO}(\B_{1/2})}
\leq c\left(\mint_{\B_1}\snr{Dv_i}^2\dy\right)^{1/2}
+c\nr{\mu}_{L^\infty(B_{\varrho_x}(x))}\leq c\,.
$$
Finally, since $\bM$ is H\"older continuous, with
$\nr{\bM}_{C^{0,\alpha}(\B_1)}\leq c$, its entries are
multipliers of $\mathrm{BMO}(\B_{1/2})$, with multiplier norms
bounded in terms of $n$ and $p$ only, see
\cite[Proposition~1.6, (1.14)]{Acq}.
Therefore, recalling \rif{bmolinear} and the preceding
$L^2$-estimate, we obtain
$$
[\bM Dv_i]_{\mathrm{BMO}(\B_{1/2})}
\leq c[Dv_i]_{\mathrm{BMO}(\B_{1/2})}
+c\nr{Dv_i}_{L^2(\B_1)}\leq c\,.
$$
Recalling \rif{bmocol}, scaling back and summing over $i$,
we conclude that
$[Da(Du)]_{\mathrm{BMO}(B_{\varrho_x/2}(x))}\leq c$.
Combining this last estimate with \rif{bmolarge} for
$r\geq\varrho_x/2$, and recalling that $x\in\B_1$ is arbitrary,
we obtain \rif{provina} and the proof is complete.
\end{proof}
For the reader's convenience, we record the following
consequence of \cite[Theorem~4.1, (4.2)]{Acq},
used in the preceding proof.
 \begin{lemma}\label{l.bmolinear}
Let $\bM\in C^{0,\alpha}(\B_1;\er^{n\times n})$,
$\alpha\in(0,1)$, be such that
$$
\snr{\bM(x)}\leq\Lambda_0\,,\qquad
\frac{1}{\Lambda_0}\snr{\xi}^2
\leq\langle\bM(x)\xi,\xi\rangle
\qquad\mbox{and}\qquad
[\bM]_{0,\alpha;\B_1}\leq L_0
$$
hold for every $x\in\B_1$ and $\xi\in\er^n$.
Let $v\in W^{1,2}(\B_1)$ be a weak solution to
$$
-\di(\bM Dv)=\di g\qquad\mbox{in }\B_1\,,
$$
where $g\in\mathrm{BMO}(\B_1;\er^n)\cap L^2(\B_1;\er^n)$.
Then $Dv\in\mathrm{BMO}(\B_{1/2};\er^n)$ and
$$
[Dv]_{\mathrm{BMO}(\B_{1/2})}
\leq c\left(\mint_{\B_1}\snr{Dv}^2\dx\right)^{1/2}
+c[g]_{\mathrm{BMO}(\B_1)}\,,
$$
where $c\equiv c(n,\Lambda_0,L_0,\alpha)$.
\end{lemma}


\begin{thebibliography}{DKM26}

\bibitem[AM07]{AM} E. Acerbi, G. Mingione, Gradient estimates for a class of parabolic systems, \emph{Duke Math. J.} 136, 285--320 (2007).

\bibitem[Acq92]{Acq} P. Acquistapace, On BMO regularity for linear elliptic systems, \emph{Ann. Mat. Pura Appl. (IV)} 161, 231--269 (1992).

\bibitem[AC25]{AC} C. A. Antonini, A. Cianchi, Global Lipschitz
regularity in anisotropic elliptic problems with natural
gradient growth,
\href{https://arxiv.org/abs/2507.14606v2}{arXiv:2507.14606v2} (2025).

\bibitem[ATU17]{ATU1} D. J. Ara\'ujo, E. V. Teixeira, J. M. Urbano, A proof of the $C^{p'}$-regularity conjecture in the plane, \emph{Adv. Math.} 316, 541--553 (2017).

\bibitem[ATU18]{ATU2} D. J. Ara\'ujo, E. V. Teixeira, J. M. Urbano, Towards the $C^{p'}$-regularity conjecture in higher dimensions, \emph{Int. Math. Res. Not. IMRN} 2018, 6481--6495 (2018).

\bibitem[AKM18]{AKM} B. Avelin, T. Kuusi, G. Mingione, Nonlinear Calder\'on-Zygmund theory in the limiting case, \emph{Arch. Ration. Mech. Anal.} 227, 663--714 (2018).

\bibitem[BK05]{BK} A. Baernstein II, L. V. Kovalev, On H\"older regularity for elliptic equations of non-divergence type in the plane, \emph{Ann. Sc. Norm. Super. Pisa Cl. Sci. (5)} 4, 295--317 (2005).

\bibitem[BDFDKMN26]{BDFDKMN}
L. Behn, C. De Filippis, L. Diening, T. Kuusi,
G. Mingione, S. Nowak (contributors),
The $C^{p'}$-conjecture,
\href{https://hexagonmath.org/2612.01798v1}
{hexagon:2612.01798v1} (2026).

\bibitem[BI87]{BI} B. Bojarski, T. Iwaniec, $p$-harmonic equation and quasiregular mappings, \emph{Banach Center Publ.} 19, 25--38 (1987).


\bibitem[BK22]{BK22}
S.-S. Byun, W. Kim,
Global Calder\'on-Zygmund estimate for $p$-Laplacian parabolic system,
\emph{Math. Ann.} 383, 77--118 (2022).

\bibitem[BOR16]{BOR}
S.-S. Byun, J. Ok, S. Ryu,
Global gradient estimates for elliptic equations of
$p(x)$-Laplacian type with BMO nonlinearity,
\emph{J. Reine Angew. Math.} 715, 1--38 (2016).



\bibitem[BW04]{BW}
S.-S. Byun, L. Wang,
Elliptic equations with BMO coefficients in Reifenberg domains,
\emph{Comm. Pure Appl. Math.} 57, 1283--1310 (2004).




\bibitem[CP98]{CP} L. A. Caffarelli, I. Peral, On $W^{1,p}$ estimates for elliptic equations in
divergence form, \emph{Comm. Pure Appl. Math.} 51, 1--21 (1998).

\bibitem[CZ52]{cz52}
A. P. Calder\'on, A. Zygmund,
On the existence of certain singular integrals.
\emph{Acta Math.} 88, 85--139 (1952).



\bibitem[CM18]{CM} A. Cianchi, V. Maz'ya, Second-order two-sided estimates in nonlinear elliptic problems, \emph{Arch. Ration. Mech. Anal.} 229, 569--599 (2018).

\bibitem[CM20]{cm20}
A. Cianchi, V.~G. Maz'ya,
Second-order regularity for parabolic $p$-Laplace problems.
\emph{J. Geom. Anal.} 30, 1565--1583 (2020).

\bibitem[DKM26]{DKM} C. De Filippis, T. Kuusi, G. Mingione, Nonlinear Calder\'on-Zygmund theorems, \href{https://arxiv.org/abs/2612.00590v1}{arXiv:2612.00590v1} (2026).

\bibitem[DiB83]{DB} E. DiBenedetto, $C^{1+\alpha}$ local regularity of weak solutions of degenerate elliptic equations, \emph{Nonlinear Anal.} 7, 827--850 (1983).


\bibitem[DM93]{dm93}
E. DiBenedetto, J. J. Manfredi,
On the higher integrability of the gradient of weak solutions
of certain degenerate elliptic systems,
\emph{Amer. J. Math.} 115, 1107--1134 (1993).

\bibitem[DK10]{DK}
H. Dong, D. Kim,
Elliptic equations in divergence form with partially BMO coefficients,
\emph{Arch. Ration. Mech. Anal.} 196, 25--70 (2010).



\bibitem[DM04]{dm04}
F. Duzaar, G. Mingione, Regularity for degenerate elliptic
problems via $p$-harmonic approximation,
\emph{Ann. Inst. H. Poincar\'e C Anal. Non Lin\'eaire}
21, 735--766 (2004).

\bibitem[DM09]{dm09}
F. Duzaar, G. Mingione, Harmonic type approximation lemmas,
\emph{J. Math. Anal. Appl.} 352, 301--335 (2009).



\bibitem[GT01]{GT} D. Gilbarg, N. S. Trudinger, \emph{Elliptic partial differential equations of second order}, Classics in Mathematics, Springer-Verlag, Berlin, 2001.

\bibitem[Giu03]{Gi} E. Giusti, \emph{Direct methods in the calculus of variations}, World Scientific Publishing Co., Inc., River Edge, NJ, 2003.


\bibitem[Iw83]{Iw} T. Iwaniec, Projections onto gradient fields and $L^p$-estimates for
degenerated elliptic operators, \emph{Studia Math.} 75, 293--312 (1983).


\bibitem[IM89]{IM} T. Iwaniec, J. J. Manfredi, Regularity of $p$-harmonic functions on the plane, \emph{Rev. Mat. Iberoamericana} 5, 1--19 (1989).

\bibitem[Kry07]{Kry} N. V. Krylov,
Parabolic and elliptic equations with VMO coefficients,
\emph{Comm. Partial Differential Equations} 32, 453--475 (2007).



\bibitem[KM13]{km13}
T. Kuusi, G. Mingione, Linear potentials in nonlinear potential theory,
\emph{Arch. Ration. Mech. Anal.} 207, 215--246 (2013).


\bibitem[KM18]{km18}
T. Kuusi, G. Mingione,
Vectorial nonlinear potential theory.
\emph{J. Eur. Math. Soc.} 20, 929--1004 (2018).


\bibitem[LO26]{LO}
T. Lee, J. Oh, Proof of the $C^{p'}$-regularity conjecture,
\href{https://arxiv.org/abs/2612.21067v1}{arXiv:2612.21067v1} (2026).


\bibitem[LM07]{lm07}
G. Leoni, M. Morini, Necessary and sufficient conditions
for the chain rule in $W^{1,1}_{\loc}(\mathbb R^N;\mathbb R^d)$
and $BV_{\loc}(\mathbb R^N;\mathbb R^d)$.
\emph{J. Eur. Math. Soc.} 9, 219--252 (2007).


\bibitem[Man86]{man86}
J. J. Manfredi,
Regularity of the gradient for a class of nonlinear possibly
degenerate elliptic equations.
Ph.D. Dissertation, Washington University in St. Louis (1986).


\bibitem[Man88]{man88}
J. J. Manfredi,
Regularity for minima of functionals with $p$-growth.
\emph{J. Diff. Equ.} 76, 203--212 (1988).


\bibitem[Min07]{min7} G. Mingione, The Calder\'on-Zygmund theory for elliptic problems with measure data, \emph{Ann. Sc. Norm. Super. Pisa Cl. Sci. (V)} 6, 195--261 (2007).

\bibitem[Min10]{min10}
G. Mingione, Gradient estimates below the duality exponent. \emph{Math. Ann.} 346, 571--627 (2010).

\bibitem[Uhl77]{Uh} K. Uhlenbeck, Regularity for a class of non-linear elliptic systems, \emph{Acta Math.} 138, 219--240 (1977).

\bibitem[Ura68]{Ur} N. N. Ural'tseva, Degenerate quasilinear elliptic systems, \emph{Zap. Nau\v{c}n. Sem. Leningrad. Otdel. Mat. Inst. Steklov. (LOMI)} 7, 184--222 (1968).

\end{thebibliography}
\end{document}